\documentclass[10pt,psamsfonts]{amsart}
\usepackage{amsmath}
\usepackage{amsthm}
\usepackage{amssymb}
\usepackage{amscd}
\usepackage{amsfonts}
\usepackage{amsbsy}
\usepackage{graphicx}
\usepackage[dvips]{psfrag}
\usepackage{array}
\usepackage{color}
\usepackage{epsfig}
\usepackage{url}
\usepackage{overpic}
\usepackage{tikz-cd}
\usepackage{enumitem}
\usepackage{hyperref}
\usepackage{soul}
\usepackage{float}
\usepackage[normalem]{ulem}
\usepackage{nccmath}
\usepackage[foot]{amsaddr}
\usepackage{cleveref}

\usepackage{textcomp}

\newcolumntype{L}{>{\displaystyle}l}
\newcolumntype{C}{>{\displaystyle}c}
\newcolumntype{R}{>{\displaystyle}r}

\newcommand{\R}{\ensuremath{\mathbb{R}}}
\newcommand{\N}{\ensuremath{\mathbb{N}}}

\newcommand{\bp}{{\bf p}}
\newcommand{\bq}{{\bf q}}

\newcommand{\Id}{\mathrm{Id}}

\def\p{\partial}
\def\e{\varepsilon}

\newtheorem {theorem} {Theorem}
\newtheorem {definition} {Definition}
\newtheorem {proposition}{Proposition}
\newtheorem {corollary}{Corollary}
\newtheorem {lemma}{Lemma}

\newtheorem {remark}{Remark}

\newtheorem {mtheorem} {Theorem}

\newtheorem*{hypothesis}{Hypothesis}

\crefname{mtheorem}{Theorem}{Theorems}
\Crefname{mtheorem}{Theorem}{Theorems}

\usepackage{mathpazo}

\begin{document}
\renewcommand{\arraystretch}{1.5}

\title[Bifurcations in near-identity families of maps]
{Bifurcations in near-identity families of maps}

\author[]
{Pedro C.C.R. Pereira}

\address{Universidade Estadual Paulista (UNESP), Instituto de Biociências, Letras e Ciências Exatas, São José do Rio Preto, SP, Brasil}
\email{pccr.pereira@unesp.br}



\begin{abstract}
We provide sufficient conditions for a parameter-dependent family of diffeomorphisms $(x,\mu) \mapsto \Pi(x,\mu,\e)$, with $x \in \R^n$ and $n \geq 1$, to undergo specific local bifurcations when the family is an $\mathcal{O}(\e^l)$ perturbation of the identity map. The conditions are stated explicitly in terms of the displacement function associated with $\Pi$. We then apply this novel methodology to averaging theory, generalizing available results on the bifurcation of periodic solutions and invariant tori in perturbed non-autonomous differential systems.
\end{abstract}

\maketitle

\section{Introduction}

We consider smooth families of maps $\Pi(x,\mu,\e)$ that degenerate to the identity---i.e., $\Pi(x,\mu,0) = x$ at the singular limit $\e=0$. The dynamics of these families for sufficiently small $\e \neq 0$ resist direct analysis via classical bifurcation theory, as the singular limit itself conveys no relevant information about the unfolding of the system.

Nevertheless, local descriptions of such systems have been successfully obtained in the context of averaging theory (see \cite{CandidoNovaes2020}, \cite[Theorem 4.3.1]{Guckenheimer:1983:NO}, and \cite{PereiraJeffreyNovaes2026}). In this setting, $\Pi$ typically arises as a return map, utilized to detect periodic orbits and invariant manifolds in families of perturbed non-autonomous periodic differential equations \cite{Guckenheimer:1983:NO,NovaesPereira2023,PereiraNovaesCandido2023}. 

In this paper, we abstract the methodology from averaging theory to establish a broader framework for analyzing bifurcations in any smooth family $\Pi$ near such a singular limit. Specifically, we provide sufficient conditions for the perturbed maps $\Pi_\e(x,\mu) := \Pi(x,\mu,\e)$, with $\e \neq 0$ fixed and sufficiently small, to undergo known bifurcations types. These conditions are formulated in terms of an associated family of differential equations derived from the first non-vanishing order of the displacement function $\Delta = \Pi - \Id$. We remark that a similar methodology to ours was recently proven effective for studying invariant tori in 3D piecewise linear vector fields \cite{CandidoNovaesRivera2026}.

Finally, many of the findings of this paper are, even when reapplied to the original problem of investigating bifurcations within the method of averaging, more general than the ones available hitherto in the literature. Hence, we also state novel results pertaining to bifurcations in the theory of averaging.

\section{Statement of results}
\subsection{Setting and assumptions} \label{sec:settingassumptions}
Let $n, \, d\in \N$ and consider a family of maps $\Pi(x,\mu,\e)$, defined for $x \in D \subset \R^n,$ with parameters $\mu =(\mu_1,\ldots,\mu_d) \in \R^d$ and $\e \in \R$.
For fixed values of the parameters, the function $\Delta(x,\mu,\e): = \Pi(x,\mu,\e) - x$ is called the displacement function of $\Pi$, as it provides the ``displacement'' of each $x$ under one application of $\Pi$.

Under assumptions of regularity, we can perform a power series expansion of $\Delta$ in $\e$ up to any order $l \in \N^*$:
\begin{align}
	\Delta(x,\mu,\e) = \Delta_0(x,\mu) + \e \Delta_1(x,\mu)+ \cdots +\e^l \Delta_l(x,\mu,\e), \; l \in \mathbb{N^*}.
\end{align}
The singular limit $\Pi(x,\mu,0)=x$ implies that $\Delta_0 =0$, so we assume that $l \in \mathbb{N^*}$ is the first positive integer for which $\Delta_l \neq0$. Throughout the paper, $\Delta_l$ will generally be assumed $C^\infty$, although we will remark when weaker regularity hypotheses are sufficient.

With our assumptions, $(x,\mu)\mapsto \Pi(x,\mu,\e)$ is an $\mathcal{O}(\e^l)$ perturbation of the identity. In practice, we are assigning two different roles for the parameters of $\Pi$: whilst $\e$ measures the size of the perturbation compared to the identity, $\mu$ is still a ``\textit{bona fide}'' parameter, under whose variation we would like to study the evolution of
\begin{align*}
	\Pi(x,\mu,\e) = x + \e^l \Delta_l(x,\mu,\e).
\end{align*}

Many of our results consist in comparing the bifurcations of the family $\Pi$ with those of the following family of autonomous differential equations.
\begin{definition} \label{def:normdisplacDE}
	The \textit{normalized displacement family of differential equations} associated to $\Pi$ is
	\begin{align}\label{eq:dispfamily}
		\dot x = \Delta_l(x,\mu,\e).
	\end{align}
\end{definition}
\noindent Only the first orders of \eqref{eq:dispfamily} in $\e$ are assumed to be known for many of our results. Thus, expanding $\Delta_l(x,\mu,\e)$ in terms of $\e$ near $0$, we write
\begin{align} \label{eq:statementexpansiondeltal}
	\Delta_l(x,\mu,\e) = \Delta^{(0)}_{l} (x,\mu) + \e \Delta^{(1)}_{l}(x,\mu) + \cdots + \e^k \Delta^{(k)}_{l}(x,\mu) + \e^{k+1} R_l(x,\mu,\e),
\end{align}
where $k \in \mathbb{N^*}$ is the order of truncation. Neglecting terms of order $\e^{k+1}$ in \cref{eq:statementexpansiondeltal}, we obtain a new function
\begin{align}
	\Delta_{l,\text{tr:}k} (x,\mu,\e):=\Delta^{(0)}_{l} (x,\mu) + \e \Delta^{(1)}_{l}(x,\mu) + \cdots + \e^k \Delta^{(k)}_{l}(x,\mu),
\end{align}
named the \textbf{$k$-truncated normalized displacement function}. Naturally, this induces a new family of differential equations that we may investigate:

\begin{definition}
	The $k$-truncated normalized displacement family of differential equations associated to $\Pi$ is
	\begin{align}\label{eq:truncateddispfamily}
		\dot x = \Delta_{l,\textnormal{tr:}k} (x,\mu,\e).
	\end{align} 
	The $0$-truncated normalized displacement family \begin{equation}\label{eq:guidingfamily}
		\dot x = \Delta_l^{(0)}(x,\mu)
	\end{equation} is said to be the guiding family of $\Pi$.
\end{definition}
This paper links specific bifurcation types in $\Pi$ to its guiding family by identifying sufficient conditions on the latter that dictate the former. Furthermore, by applying higher-order truncation to a single bifurcation type, we provide an example of how broader conditions can be established.

\subsection{Bifurcations associated to one degenerate eigenvalue}\label{sec:StatementCorank1}
First, we focus on the case where \eqref{eq:guidingfamily} has an equilibrium $(x_*,\mu_*)$ satisfying the following hypothesis:
\begin{hypothesis}[$Z$]
	Exactly one simple eigenvalue of $\frac{\p \Delta^{(0)}_l}{\p x}(x_*,\mu_*)$ is zero, all others having non-zero real parts.
\end{hypothesis}

For convenience, any bifurcation whose center of organization satisfies $(Z)$ is said to be of \textbf{center-dimension one}. The fold (or saddle-node) and cusp bifurcations \cite[Chapters 3 and 8]{Kuznetsov2023} are important examples. Bifurcations of center dimension one are organized by Arnold's adjacent $A_d$ classes \cite{Arnold--etal1994}. Hereafter, we denote by $n_s$ and $n_u$ the number of eigenvalues of the matrix appearing in $(Z)$ with, respectively, negative and positive real parts. It is easy to see that $n_s+n_u =n-1$.

In order to describe the dynamics of $\Pi$, we will make use of the notion of saddle suspension. Essentially, it provides a family of maps that behaves like an archetypal hyperbolic linear map, except in a chosen linear subspace to which the more ``degenerate'' dynamics is contained. The precise definition is as follows.
\begin{definition}
	The $(n_s,n_u,\sigma_s,\sigma_u)$-saddle suspension of a $d$-parameter $m$-dimensional family $p(z,\lambda)$ of maps:
	\begin{equation}
		(z,u,v) \mapsto \left(p(z,\lambda), \left[\begin{array}{cccc}
			\sigma_s \frac{1}{2} & 0 &  \cdots & 0 \\
			0 & \frac{1}{2} & \cdots & 0 
			\\ 0 & 0 & \ddots & 0 \\
			0 & 0 &0 & \frac{1}{2}
		\end{array}\right] u,  \left[\begin{array}{cccc}
			\sigma_u \frac{3}{2} & 0 &  \cdots & 0 \\
			0 & \frac{3}{2} & \cdots & 0 
			\\ 0 & 0 & \ddots & 0 \\
			0 & 0 &0 & \frac{3}{2}
		\end{array}\right] v \right)
	\end{equation}
	with $z \in \R^m$, $u \in \R^{n_s}$, $v \in \R^{n_u}$, and $\lambda \in \R^d$. The symbols $\sigma_s$ and $\sigma_u$ can take the values $1$ or $-1$, which can be more simply denoted by $+$ and $-$, respectively.
\end{definition}

The main result of this section describes the bifurcations of $\Pi$ up to topological equivalence with saddle suspensions of 1D model families of maps. Its hypotheses are stated in terms of $\mathcal{K}$-equivalence (also known as contact equivalence) of $C^\infty$ families, an useful concept borrowed from Singularity Theory which we introduce properly in \Cref{sec:prelmainA}, along with a set of explicit algebraic conditions that can replace it in the case treated here.

\begin{mtheorem}\label{thm:mainA}
	Let $\Pi(x,\mu,\e) = x + \e^l \Delta_l(x,\mu,\e)$ be a $(d+1)$-parameter near-identity family of maps such that $(x_*,\mu_*)$ is an equilibrium of the guiding family $(x,\mu) \mapsto \Delta_l^{(0)}(x,\mu)$ satisfying $(Z)$. If this guiding family is $\mathcal{K}$-equivalent at $(x_*,\mu_*)$ to the family $\mathcal{C}^n_{1^d}(z,\lambda) = \left(\mathcal{U}_{1^d}(z_1,\lambda), z_2\right)$,
	\begin{equation} \label{eq:Kuniversalfamily}
		\mathcal{U}_{1^d}: (z_1, \lambda) \mapsto z_1^{d+1} +\lambda_{d-1} z_1^{d-1} + \ldots + \lambda_1 z_1 + \lambda_0,
	\end{equation}
	at $(0,0)$, with $z = (z_1, z_2) \in \R \times \R^{n-1}$ and $\lambda = (\lambda_0, \ldots, \lambda_{d-1}) \in \R^d$, then there are $\e_*>0$ and smooth functions $\tilde{x}:(-\e_*,\e_*) \to \R^n$ and $\tilde{\mu}:(-\e_*,\e_*) \to \R^d$ such that $(\tilde{x}(0),\tilde{\mu}(0)) = (x_*,\mu_*)$ and, for each $\e \in (0,\e_*)$, the family $(x,\mu) \mapsto \Pi(x,\mu,\e)$ is locally topologically equivalent near $(\tilde{x}(\e),\tilde{\mu}(\e))$ to the $(n_s,n_u,+,+)$-saddle suspension near $(0,0)$ of one of the two $d$-parameter, one-dimensional family of maps given by
	\begin{equation} \label{eq:topcanfamily}
		(y,\alpha) \mapsto y \pm y^{d+1} + \alpha_{d-1} y^{d-1} + \ldots + \alpha_1 y + \alpha_0.
	\end{equation}
\end{mtheorem}
If $d$ is odd, then both families appearing in the conclusion of \Cref{thm:mainA} (with highest order term $y^{d+1}$ or $-y^{d+1}$) are themselves topologically equivalent under the transformation $(y,\alpha) \rightarrow(y',\alpha')$ given by $$(y',\alpha'_0,\alpha'_1,\ldots,\alpha'_{d-1},\alpha'_d)= (-y,-\alpha_0,\alpha_1,\ldots,-\alpha_{d-1},\alpha_d).$$
Otherwise, if $d$ is even, the sign of the relevant family must agree with the sign of the first non-zero derivative of the restriction of the vector field $\dot x = \Delta_l^{(0)}(x,\mu_*)$ to its center manifold at $x=0$.

In \Cref{sec:UC}, we provide an algebraic characterization of the hypothesis concerning $\mathcal{K}$-equivalence appearing in \Cref{thm:mainA}. With this characterization, one can deduce algebraically explicit sufficient conditions for the hypotheses of \Cref{thm:main} to  hold. We state the simplest case $d=1$ of the saddle-node bifurcation as a Corollary for illustration. Analogous conditions can be similarly found for any choice of $d$.

\begin{corollary}
	Let $\Pi(x,\mu,\e) = x + \e^l \Delta_l(x,\mu,\e)$ be a one-parameter near-identity family of maps such that $(x_*,\mu_*)$ is an equilibrium of the guiding family $(x,\mu) \mapsto \Delta_l^{(0)}(x,\mu)$ satisfying $(Z)$. 
	
	Denote the function $x \mapsto \Delta_l^{(0)}(x,\mu_*)$ by $f = (f_1,\ldots, f_n)$ and the determinant of its Jacobian matrix by $B(x):= \det (Df(x))$. Assume that $B(x_*) = 0$, that any choice of $n-1$ columns of $Df(x_*)$ is linearly independent, and that
	$$\det \left(\frac{\p (f_1,\ldots, f_{i-1}, B, f_{i+1}, \ldots, f_n)}{\p (x_1,x_2,\ldots,x_n)}\right)(x_*) \neq 0$$ for some $i \in \{1,\ldots,n\}$. If, moreover, $$\det \left(\frac{\p (f_1,\ldots, f_n, B)}{\p (x_1,x_2,\ldots,x_n,\mu)}\right)(x_*) \neq 0,$$ then there are $\e_*>0$ and smooth functions $\tilde{x}:(-\e_*,\e_*) \to \R^n$ and $\tilde{\mu}:(-\e_*,\e_*) \to \R^d$ such that $(\tilde{x}(0),\tilde{\mu}(0)) = (x_*,\mu_*)$ and, for each $\e \in (0,\e_*)$, the family $(x,\mu) \mapsto \Pi(x,\mu,\e)$ is locally topologically equivalent near $(\tilde{x}(\e),\tilde{\mu}(\e))$ to the $(n_s,n_u,+,+)$-saddle suspension near $(0,0)$ of the one-dimensional one-parameter family of maps given by
	\begin{equation} \label{eq:foldfamily}
		(y,\alpha) \mapsto y \pm y^{2} + \alpha.
	\end{equation}
\end{corollary}

\subsection{Bifurcations associated to a pair of imaginary eigenvalues} \label{sec:StatementNS}
We also consider the case when $n\geq2$ and the guiding family has an equilibrium point $(x_*,\mu_*)$ satisfying the following hypothesis.
\begin{hypothesis}[$H$]
	$\frac{\p \Delta_l^{(0)}}{\p x}(x_*,\mu_*)$ has exactly one pair of conjugated purely imaginary eigenvalues $\pm i \omega_0$, $\omega_0>0$, all others having non-zero real parts.
\end{hypothesis}
In this context, we provide sufficient conditions---given in terms of the truncated normalized displacement family---for $\Pi_\e: (x,\mu) \mapsto \Pi(x,\mu,\e)$ to undergo a Neimark-Sacker bifurcation (without strong resonances) \cite{Neimark1959,Sacker1964}, i.e., for a unique invariant closed curve to bifurcate due to the change of stability of a persisting fixed-point.

Fix $d=1$, so that $\mu$ is a real parameter. We substitute the hypothesis of $\mathcal{K}$-equivalence to a known family with a transversality condition. More precisely, since the equilibrium $(x_*,\mu_*)$ is nondegenerate on account of $(H)$, there is a unique curve $\xi_0(\mu)$ defined for small $\mu$ such that $\Delta_l^{(0)}(\xi_0(\mu),\mu) =0 $. Smoothness of simple eigenvalues of a matrix with respect to its entries ensures that the Jacobian matrix $\frac{\p \Delta_l^{(0)}}{\p x}(\xi_0(\mu),\mu)$ must have a pair of conjugated complex eigenvalues $\alpha_0(\mu) \pm i \beta(\mu)$ such that $\alpha_0(\mu_*)=0$ and $\beta_0(\mu_*)=\omega_0$. The second hypothesis is concerned with transversality of the family $\Delta_l^{(0)}(\xi_0(\mu),\mu)$ with respect to the ``surface'' of points satisfying $(H)$. 

\begin{hypothesis}[$T$] \label{hypothesisT} $\alpha'(\mu_*) \neq 0$. 
\end{hypothesis}

For convenience, we name families satisfying hypotheses $(H)$ and $(T)$ as follows.
\begin{definition} \label{def:Hopfpoints}
	Any family $ \Delta_l^{(0)}(x,\mu)$ with an equilibrium point $(x_*,\mu_*)$ satisfying $(H)$ alone is said to have a \textbf{Hopf point} at $(x,\mu)=(x_*,\mu_*)$. If $(H)$ and $(T)$ are satisfied by this family, it is said to have a \textbf{transversal Hopf point} at $(x,\mu)=(x_*,\mu_*)$.
\end{definition}
\noindent Generically, families with transversal Hopf points undergo Hopf bifurcations (see e.g. \cite{Kuznetsov2023}), under which a limit cycle bifurcates from an equilibrium because of changes in stability. The decisive factor in determining whether a family is generic in that sense is its first Lyapunov coefficient $\ell_1$. A formula for this quantity will be provided in \cref{sec:FLCH} due to its presence in the hypotheses of the main result of this section, which is stated below.

\begin{mtheorem}\label{thm:main}
	Let $\Pi(x,\mu,\e) = x + \e^l \Delta_l(x,\mu,\e)$ be a $2$-parameter near-identity family of maps such that $(x_*,\mu_*)$ is an equilibrium of the guiding family $(x,\mu) \mapsto \Delta_l^{(0)}(x,\mu)$ satisfying $(H)$. If the guiding family $\dot x = \Delta_l^{(0)} (x,\mu)$ is a generic Hopf family at $(x_*,\mu_*)$---i.e., $(x_*,\mu_*)$ is a tranversal Hopf point for which $\ell_1 \neq0$---then, for sufficiently small values of $\e$, the family of diffeomorphisms $(x,\mu) \mapsto \Pi(x,\mu,\e)$ undergoes a Neimark-Sacker bifurcation at $(\tilde{x}(\e),\tilde{\mu}(\e))$, where $\tilde{x}(\e)$ and $\tilde{\mu}(\e)$ are smooth functions satisfying $(\tilde{x}(0),\tilde{\mu}(0)) = (x_*,\mu_*)$. In other words, a locally unique invariant closed curve of $x \mapsto \Pi(x,\mu,\e)$ bifurcates from the fixed-point $\tilde{x}(\e)$ as $\mu$ crosses $\tilde{\mu}(\e)$.
\end{mtheorem}

In fact, we prove a stronger result, with broader conditions depending on the $k$-truncated normalized displacement family, which can be seen as a direct generalization of \cite[Theorem B]{CandidoNovaes2020} to the $n$-dimensional case. In order to state them, let any order of truncation $k \in \N$ be assumed for $\Delta_{l,\text{tr:}k}$. If $(H)$ and $(T)$ are satisfied, we will show that, for each sufficiently small $\e$ fixed, \eqref{eq:truncateddispfamily} also admits a locally unique transversal Hopf point, denoted by $$(x_\text{tr}(\e),\mu_\text{tr}(\e)).$$
For each $\e$, this point is associated to a first Lyapunov coefficient $\ell_1^{\e,\text{tr}:k}$, whose formal Taylor expansion at $\e=0$ is set to be
\begin{align}
	\ell_1^{\e,\text{tr:}k} = \sum_{j=0}^{\infty} \e^j \ell^{\text{tr}:k}_{1,j}
\end{align}
The broader set of sufficient conditions for a Neimark-Sacker bifurcation of $\Pi$ is given by the following theorem.
\begin{mtheorem}\label{thm:mainC}
	Let $k \in \N$ and $\Pi(x,\mu,\e) = x + \e^l \Delta_l(x,\mu,\e)$ be a $2$-parameter near-identity family of smooth maps such that $(x_*,\mu_*)$ is an equilibrium of the guiding family $(x,\mu) \mapsto \Delta_l^{(0)}(x,\mu)$ satisfying $(H)$, and define $m := \min \{l,k+1\}$. Suppose that the guiding family $\dot x = \Delta^{(0)}_l(x,\mu)$ has a transversal Hopf point $(x_*,\mu_*)$ and there is $N \in \{0,1,\ldots, m-1\}$ such that $\ell^{\text{tr:}k}_{1,N}\neq0$. Then, there is $\e_*>0$ and smooth functions $\tilde{x}:(-\e_*,\e_*) \to \R^n$ and $\tilde{\mu}:(-\e_*,\e_*) \to \R^d$ such that $(x(0),\mu(0)) = (x_*,\mu_*)$ and, for each $\e \in (0,\e_*)$, the family $(x,\mu) \mapsto \Pi(x,\mu,\e)$ undergoes a Neimark-Sacker bifurcation (without strong resonances) at $(\tilde{x}(\e),\tilde{\mu}(\e))$, where $\tilde{x}(\e)$ and $\tilde{\mu}(\e)$ are smooth functions satisfying $(\tilde{x}(0),\tilde{\mu}(0)) = (x_*,\mu_*)$. In other words, a locally unique invariant closed curve of $x \mapsto \Pi(x,\mu,\e)$ bifurcates from the fixed-point $\tilde{x}(\e)$ as $\mu$ crosses $\tilde{\mu}(\e)$.
\end{mtheorem}

From \Cref{thm:mainC} with $k=0$, it follows that $\ell_1^{\e,\text{tr:}0} = \ell^{\text{tr:}0}_{1,0}$ is exactly the first Lyapunov coefficient of the guiding family, and we obtain \Cref{thm:main} as a corollary. Thus, we will only present a prove of the more general \Cref{thm:mainC} in this paper.

\begin{remark}
	For \Cref{thm:mainC}, we need not have assumed that $\Delta_l$ is of class $C^\infty$, only $C^{k+2}$. This is evident from its proof.
\end{remark}

\begin{remark}
 When explicit calculation is required, we remark that each $ \ell^{\text{tr}:k}_{1,j}$ depends only on the first $j$ coefficients of the formal power series of the functions $x_\text{tr}(\e)$ and $\mu_\text{tr}(\e)$, which can be readily obtained by considering that $\Delta_{l,\text{tr:}k}(x_\text{tr}(\e),\mu_\text{tr}(\e),\e)$ is a Hopf point.
\end{remark}

\section{Application: bifurcations in the method of averaging}

The method of averaging (also known as averaging theory) can be broadly described as investigating differential systems of the form
\begin{equation} \label{eq:avgpresent}
	\dot x = \e f(t,x,\e),
\end{equation}
where $f$ is $T$-periodic in $t$ and $\e \in \R$ is a small parameter. Although not complete, since almost periodic functions can also be studied using the method, this description is sufficient for the purposes of this paper.

In \eqref{eq:avgpresent}, a relatively quick $T$-periodic oscillation of the function is contrasted slow drift of its solutions, whose derivatives are $\mathcal{O}(\e)$. The idea behind the method of averaging is to isolate this slow drift by “averaging out” the quick oscillatory motion, replacing \eqref{eq:avgpresent} with its averaged form:
\begin{equation}
	\dot z = \e \overline{f}(z), \quad \text{where} \quad \overline{f}(z) = \frac{1}{T}\int_0^T f(t,z,0)\, dt.
\end{equation}
Initially, this was done heuristically to calculate long-term variations of quantities in celestial mechanics, but the method was given a rigorous foundation in the 20th century \cite{Fatou1928,KrylovBogoliubov1937}. In what follows, we present a brief introduction to its modern formulation, including higher-order analysis, with a focus on finding invariant manifolds and periodic orbits.

 Let $n,\, r, \, d, \, k \geq 1$ be positive integers, and consider a $(d+1)$-parameter family 
\begin{equation} \label{eq:mainone}
	\begin{aligned}
		&\dot x = \sum_{j=1}^k\e^j F_j(t,x,\mu) + \e^{k+1} \tilde{F}(t,x,\mu,\e), \\ & (t,x,\mu,\e) \in \R \times D \times \Lambda \times (-\e_0,\e_0) 
	\end{aligned}
\end{equation}
of non-autonomous differential equations, where $\e_0>0$, and $D$ and $\Lambda$ are open bounded subsets of $\R^n$ and $\R^d$, respectively. Assume that each $F_j$, as well as $\tilde{F}$, are $C^\infty$ functions which are also $T$-periodic in $t$ with $T>0$. Periodicity in $t$ allows us to regard \cref{eq:mainone} as the following family of autonomous systems defined in the ``extended phase space'' $\R/(T\mathbb{Z}) \times D$:
\begin{equation} \label{eq:maintwo}
	\begin{aligned}
		& \dot t =1, \\
		&\dot x = \sum_{j=1}^k\e^j F_j(t,x,\mu) + \e^{k+1} \tilde{F}(t,x,\mu,\e).
	\end{aligned}
\end{equation} 
We assume that $\e$ is a perturbative parameter to which a fixed value is assigned, and we wish to analyze the behavior of this family under changes of the other parameter $\mu \in \Lambda$.

It is known \cite[Lemma 1]{LliNovTei2014} that the stroboscopic Poincaré map $x\mapsto \Pi(x,\mu,\e)$ associated to the flow of \cref{eq:mainone} on the section $\Sigma = \{0\} \times D$ can be expanded in $\e$ as follows:
\begin{align} \label{eq:expansionPieps}
	\Pi(x,\mu,\e) = x + \sum_{j=1}^k \e^j g_j (x,\mu) + \e^{k+1} R_k(x,\mu,\e),
\end{align}
where each coefficient $g_i$ is named the \emph{averaged function of order $j$} and can be calculated using formulas also available in \cite{LliNovTei2014}. Since $\Pi$ is a return map for the section $\Sigma$, fixed-points and invariant curves of $\Pi$ correspond, respectively, to periodic orbits and invariant tori of \eqref{eq:maintwo}.

Assume that not all $g_1, \ldots, g_k$ vanish identically and let $l \in \{1,2,\ldots, k\}$ be the index of the first non-vanishing averaged function. For completeness, we remark that the system $\dot x = g_l (x,\mu)$ is known in the context of averaging as the \textit{guiding system} of \eqref{eq:mainone}. 

As per \Cref{def:normdisplacDE}, the normalized displacement family of differential equations associated to $\Pi$ in this case is given by
\begin{align}
	\dot x = \e^l \Delta_l(x,\mu,\e) = \e^l \left(\sum_{j=0}^{k-l} \e^j g_{l+j} (x,\mu) + \e^{k+1-l} R_k(x,\mu,\e)\right),
\end{align}
so that $\Delta_l^{(j)} = g_{l+j}$ for $i \in \{0,\ldots, k-l\}$. Hence, the $k$-truncated normalized displacement function is
\begin{align}
	\Delta_{l,\text{tr:}k} (x,\mu,\e):=g_l (x,\mu) + \cdots + \e^{k} g_k(x,\mu).
\end{align}
We can now apply the results obtained hitherto in the paper to obtain sufficient conditions for certain bifurcations to occur in the family of stroboscopic Poincaré maps $\Pi$. 

\subsection{Bifurcations of limit cycles}
Suppose the guiding system $\dot x = g_l(x,\mu)$ has an equilibrium satisfying $(Z)$. By applying \Cref{thm:mainA}, we can obtain sufficient conditions for the dynamics of this system near this equilibrium to fully determine the bifurcation of the Poincaré map $\Pi$. In fact, taking into account the correspondence between fixed-points of $\Pi$ and $T$-periodic orbits of \eqref{eq:maintwo}, we obtain.

\begin{theorem}\label{thm:mainAAVG}
	Suppose that $(x_*,\mu_*)$ is an equilibrium of $\dot x = g_l(x,\mu)$ satisfying $(Z)$. If, moreover, this family is $\mathcal{K}$-equivalent at $(x_*,\mu_*)$ to the family $\mathcal{C}^n_{1^d}(z,\lambda) = \left(\mathcal{U}_{1^d}(z_1,\lambda), z_2\right)$,
	\begin{equation} 
		\mathcal{U}_{1^d}: (z_1, \lambda) \mapsto z_1^{d+1} +\lambda_{d-1} z_1^{d-1} + \ldots + \lambda_1 z_1 + \lambda_0,
	\end{equation}
	at $(0,0)$, with $z = (z_1, z_2) \in \R \times \R^{n-1}$ and $\lambda = (\lambda_0, \ldots, \lambda_{d-1}) \in \R^d$, then there are $\e_*>0$ and smooth functions $\tilde{x}:(-\e_*,\e_*) \to \R^n$ and $\tilde{\mu}:(-\e_*,\e_*) \to \R^d$ such that $(\tilde{x}(0),\tilde{\mu}(0)) = (x_*,\mu_*)$ and, for each $\e \in (0,\e_*)$, the family $(x,\mu) \mapsto \Pi(x,\mu,\e)$ is locally topologically equivalent near $(\tilde{x}(\e),\tilde{\mu}(\e))$ to the $(n_s,n_u,+,+)$-saddle suspension near $(0,0)$ of one of the two $d$-parameter, one-dimensional family of maps given by
	\begin{equation}
		(y,\alpha) \mapsto y \pm y^{d+1} + \alpha_{d-1} z^{d-1} + \ldots + \alpha_1 y + \alpha_0.
	\end{equation}
	In particular, for small values of $\e$, the maximum number of $T$-periodic orbits of \eqref{eq:maintwo} that can bifurcate near $(\tilde{x}(\e),\tilde{\mu}(\e))$ is $(d+1)$, and one can always obtain exactly $(d+1)$ of them with a suitable choice of parameters $\mu$.
\end{theorem}

\subsection{Torus bifurcation}
We investigate the case where $d=1$ and the guiding system $\dot x = g_l(x,\mu)$ has a transversal Hopf point (see \Cref{def:Hopfpoints}), in which case \Cref{thm:mainC} provides sufficient conditions for $(x,\mu) \mapsto \Pi(x,\mu,\e)$ to undergo a Neimark-Sacker bifurcation. Since an invariant curve of the return map $\Pi$ is born from a fixed-point through this bifurcation, an invariant torus of \eqref{eq:maintwo} is guaranteed to bifurcate from a periodic orbit under those same conditions. The precise statement of this result, a direct generalization of \cite[Theorem B]{CandidoNovaes2020} to $n>2$, is as follows.

\begin{theorem} \label{thm:TorusBifAvg}
	Let $m := \min \{l,k+1\}$. Suppose that $\dot x = g_l(x,\mu)$ has a transversal Hopf point $(x_*,\mu_*)$ and there is $j \in \{0,1,\ldots, m-1\}$ such that $\ell^{\text{tr:}k}_{1,j}\neq0$. Then, for sufficiently small values of $\e$, the stroboscopic Poincaré map $(x,\mu) \mapsto \Pi(x,\mu,\e)$ undergoes a Neimark-Sacker bifurcation (without strong resonances) at $(\tilde{x}(\e),\tilde{\mu}(\e))$, where $\tilde{x}(\e)$ and $\tilde{\mu}(\e)$ are smooth functions satisfying $(\tilde{x}(0),\tilde{\mu}(0)) = (x_*,\mu_*)$. In particular, a torus invariant under the flow of \cref{eq:maintwo} emerges from (or collapses into) a periodic orbit starting at the point $(t,x) = (0,\tilde{x}(\e))$ as $\mu$ crosses $\tilde{\mu}(\e)$.
\end{theorem}

\section{The eigenvalues of $\Pi$}
Before effectively tackling the proof of the main results of this paper, we dedicate this section to the analysis of the eigenvalues of $\frac{\p \Pi}{\p x}$, as those influence the possible bifurcations of $\Pi$. We begin by observing that the eigenvalues of 
\begin{align}\label{eq:2thmNH->NS}
	\frac{\p \Pi}{\p x} (x,\mu,\e) = I_n + \e^l \, \frac{\p \Delta_l}{\p x}(x,\mu,\e)
\end{align}
are given by 
\begin{equation} \label{eq:EVofPi}
	\left\{1+\e^l \lambda_{\Delta_l}: \lambda_{\Delta_l} \; \text{is an eigenvalue of} \; \frac{\p \Delta_l}{\p x}(x,\mu,\e) \right\},
\end{equation} with corresponding eigenvalues of $\Pi$ and $\Delta_l$ having the same multiplicity. Note that every eigenvalue associated to $\Pi$ tends to $1$ as $\e \to0$, illustrating once more the difficulty of attempting a direct application of classic bifurcation theory.

Even so, the following Lemma establishes a relation between the degenerate eigenvalues associated to $\Pi$ for $\e \neq0$ and those associated to its guiding family.
\begin{lemma} \label{thm:maxnumberEV}
	Let $x(\e)$ and $\mu(\e)$ be continuous functions such that $x(0) = x_*$ and $\mu(0) = \mu_*$. There is $\e_L>0$ such that, if $\e \in (-\e_L,\e_L) \setminus\{0\}$, the maximum number of eigenvalues (counting multiplicity) of $\frac{\p \Pi}{\p x}(x(\e),\mu(\e),\e)$ lying on the unit circle is equal to the number of eigenvalues (counting multiplicity) of $\frac{\p \Delta^{(0)}_l}{\p x}(x_*,\mu_*)$ with zero real part.
\end{lemma}

\begin{proof}
	Applying \Cref{thm:lemmaKato} to the family $\e \mapsto \frac{\p \Delta_l}{\p x}(x(\e),\mu(\e),\e)$, we obtain a continuous path $\e \to \lambda_j(\e) = \alpha_j(\e) + i \beta_j(\e)$ for each of its eigenvalues, where $j \in \{1,\ldots,n\}$. From \eqref{eq:EVofPi}, we can then assign the path $\e \mapsto \eta_j(\e) = 1 +\e^l \lambda_j(\e)$ to each eigenvalue of $\frac{\p \Pi}{\p x}(x(\e),\mu(\e),\e)$. Direct calculation of the absolute value of $\eta_j$ yields
	\begin{align}\label{eq:4thmNH->NS}
		|\eta_j(\e)|^2 = \eta_j(\e) \, \overline{\eta}_j (\e) = 1+ 2 \e^l \alpha_j(\e) + \e^{2l} |\lambda_j(\e)|^2,
	\end{align} 
	where $\alpha_j(\e)$ is the real part of $\lambda_j(\e)$. 
	
	Let $N$ be the number of eigenvalues (counting multiplicity) of $\frac{\p \Delta^{(0)}_l}{\p x}(x_*,\mu_*)$ with zero real part. If $N= n$, the result is trivial. Otherwise, define $r_k = 1/k$ and suppose by contradiction that, for each $k \in \N$, there are $N+1$ eigenvalues from the $n$-tuple $(\eta_1(r_k), \ldots, \eta_n(r_k))$ on the unit circle. We can then find a decreasing subsequence of $(r'_{k})_{k \in \N}$ of $(r_k)_{k \in \N}$, which we also denote by $r_k$ for convenience, such that $r'_k \to 0^+$ and the same selection of $N+1$ eigenvalues $\eta_j(r'_k)$ lies on the unit circle. Without loss of generality, assume those to be $(\eta_1(r'_k), \ldots, \eta_{N+1}(r'_k))$.
	
	Fix $j \in \{1,\ldots, N+1\}$. Since $|\eta_j(r'_k)|^2 = 1$ for all $l \in \N$, it follows that
	\begin{equation}
		2 \alpha_j(r'_k) + (r'_k)^l |\lambda_j(r'_k)|^2 = 0
	\end{equation}
	for all $k \in \N$. In particular, taking the limit as $k \to \infty$, we obtain $\alpha_j(0) = 0$. Thus, there are $N+1$ eigenvalues of $\frac{\p \Delta^{(0)}_l}{\p x}(x_*,\mu_*)$ with zero real parts, namely $(\lambda_1(0),\ldots, \lambda_{N+1}(0))$. This contradicts the assumption that there were only $N$ such eigenvalues.
	
\end{proof}

\section{Preliminaries for the proof of \Cref{thm:mainA}} \label{sec:prelmainA}

\subsection{$\mathcal{K}$-equivalence}

\Cref{thm:mainA} is stated in terms of $\mathcal{K}$-equivalence (also known as contact equivalence). This concept originated in Singularity Theory as a means to study stability of mappings (see \cite{Martinet76,Mather1968,Montaldi2021}). Here, we present a quick overview along with tools aimed at facilitating the verification of the hypotheses of \Cref{thm:mainA}. 

To properly discuss $\mathcal{K}$-equivalence, we need the notion of germs. Let $X$ and $Y$ be topological spaces. A germ at a point $x_* \in X$ is an equivalence class of the following equivalence relation: two continuous maps $f:U \to Y$ and $g:U' \to Y$ defined on neighborhoods of $x_*$ are germ-equivalent at $x_0$ if there is an open neighborhood $U'' \subset U \cap U'$ of $x_*$ such that $f|_{U''} = g|_{U''}$. We will denote by $f:(X,x_*) \to (Y,y_*)$ a germ of a function $f$ at $x_*$ such that $f(x_*)=y_*$. A germ is said to be $C^\infty$ if one of its representatives is of class $C^\infty$.

For the purposes of this paper, we restrict our definition of $\mathcal{K}$-equivalence to germs $f:(\R^n,x_*)\to(\R^n,0)$, though the concept applies in much broader contexts.

\begin{definition} \label{def:Keqgerms}
	Two $C^\infty$ germs $f:(\R^n,x_*) \to (\R^n,0)$ and $g:(\R^n,x'_*) \to (\R^n,0)$ are $\mathcal{K}$-equivalent if there are germs $M:(\R^n,x_*) \to (\text{GL}_n(\R),M_0)$ and $\phi: (\R^n,x_*) \to (\R^n, x'_*)$ such that $D\phi(0)$ is invertible and
	\begin{equation}
		f(x) = M(x) \, g(\phi(x))
	\end{equation}
	holds in a neighbourhood of $x_*$.
\end{definition}

In \Cref{thm:mainA}, the hypotheses require $\mathcal{K}$-equivalence of families, which is slightly more involved than \Cref{def:Keqgerms}. The reason is that parameters need to be kept separated from coordinates. To present this notion, we first define a local family as a germ $$F:(X \times \R^d, (x_*,\lambda_*)) \to (Y,y_*).$$
The germ of $f:x \mapsto F(x,\lambda_*)$ at $x_*$ is called the critical germ of $F$, and $F$ is said to be an unfolding of $f$.

\begin{definition}
	Two $C^\infty$ families $F:(\R^n \times \R^d, (x_*,\lambda_*)) \to (\R^n,0)$ and $G:(\R^n \times \R^d, (x'_*,\lambda'_*)) \to (\R^n,0)$ are $\mathcal{K}$-equivalent if there are germs $Q:(\R^n \times \R^d, (x_*,\lambda_*)) \to (\text{GL}_n(\R),Q_0)$ and $\Phi: (\R^n \times \R^d,(x_*,\lambda_*)) \to (\R^n \times \R^d,(x'_*,\lambda'_*))$ such that $D\Phi(0,0)$ is invertible, $\Phi$ is of the form $\Phi(x,\lambda) = (\phi(x,\lambda),\zeta(\lambda))$, and 
	\begin{equation}
		F(x,\lambda) = Q(x,\lambda) \, G(\Phi(x,\lambda))
	\end{equation}
	holds in a neighborhood of $(x_*,\lambda_*)$.
\end{definition}
For convenience, we will assume that every germ is smooth throughout the rest of this section, thus omitting this qualification.

\subsection{Underlying catastrophes and verification of the hypotheses of \Cref{thm:mainA}} \label{sec:UC}

Recently, underlying catastrophes have been introduced \cite{Jeffrey2022,Jeffrey2024b,Jeffrey_2026} as a new methodological tool to aid the verification of the hypothesis concerning $\mathcal{K}$-equivalence in \Cref{thm:main}. We present a quick overview of the method below. First, we establish the nomenclature, defining the relevant notions.

\begin{definition}
	The normal form of an $n$-dimensional underlying catastrophe of corank $1$ and codimension $d$ is the family $\mathcal{C}^n_{1^d}(z,\lambda) = \left(\mathcal{U}_{1^d}(z_1,\lambda), z_2\right)$, with
	\begin{equation} \label{eq:Kuniversalfamilydef}
		\mathcal{U}_{1^d}: (z_1, \lambda) \mapsto z_1^{d+1} +\lambda_{d-1} z_1^{d-1} + \ldots + \lambda_1 z_1 + \lambda_0,
	\end{equation}
 	with $z = (z_1, z_2) \in \R \times \R^{n-1}$ and $\lambda = (\lambda_0, \ldots, \lambda_{d-1}) \in \R^d$.  	
\end{definition}
\noindent A family $F(x,\mu)$ is said to unfold an underlying catastrophe of corank $1$ and codimension $d$ at $(x_*,\mu_*)$ if it is $\mathcal{K}$-equivalent at $(x_*,\mu_*)$ to $\mathcal{C}^n_{1^d}(x,\lambda)$ at $(0,0)$. 

At $\lambda=0$, the family $\mathcal{C}^n_{1^d}$ reduces to the singular germ $(z_1^{d+1},z_2)$ at $z=0$. This germ is the center of organization of the behavior displayed by $\mathcal{C}^n_{1^d}$. In fact, if a family of differential equations $\dot x = F(x,\mu)$ admits a singular germ at $\mu=\mu_*$ that is $\mathcal{K}$-equivalent to $(z_1^{d+1},z_2)$, then $\mathcal{C}^n_{1^d}$ essentially provides the full range of possible dynamics that can be displayed by the system near that parameter value. Whether the given set of parameters $\mu$ reaches every one of those possibilities is a different matter. Hence, one can see the singular germs $\mathcal{C}^n_{1^d}(z,0)$ as a source for the changes in dynamics in applied systems.

\begin{definition}
	$f:(\R^n,x_*) \to (\R^n,0)$ is the germ of an $n$-dimensional underlying catastrophe of corank $1$ and codimension $d$ if it is $\mathcal{K}$-equivalent to the germ of $(z_1^{d+1},z_2) \in \R \times \R^{n-1}$ at $(0,0)$
\end{definition}

The definition of $\mathcal{K}$-equivalence does not make finding such singular germs directly as an easy task. However, this can be done explicitly using the following sequence of determinants. Let $f=(f_1,\ldots,f_n):(\R^n,x_*) \to (\R^n,0)$ be given and, for each $d \in \N$ and each $d$-tuple $(i_1, i_2, \ldots, i_d)$ of numbers in $\{1,\ldots,n\}$, define the quantities $\mathcal{B}_{k,i_1\cdots i_{k-1}}$, recursively for $k \in \{1,\ldots,d+1\}$, as
\begin{equation}
	\begin{aligned}
		\mathcal{B}_1(x) &= \left| \frac{\p (f_1,\ldots,f_n)}{\p (x_1,\ldots x_n)} \right|(x), \\
		\mathcal{B}_{k,i_1\cdots i_{k-1}}(x) &= \left| \frac{\p (f_1,\ldots,f_{i_k-1},\mathcal{B}_{k-1,i_1i_2,\cdots i_{k-2}},f_{i_k+1},\ldots,f_n)}{\p (x_1,\ldots x_n)} \right|(x).
	\end{aligned}
\end{equation}
Then, we can characterize germs of underlying catastrophes of corank $1$ by the following result.

\begin{lemma}[\cite{Jeffrey_2026}, Lemma 4.1] \label{thm:lemmagermUC1}
	$f:(\R^n,x_*) \to (\R^n,0)$ is the germ of an $n$-dimensional underlying catastrophe of corank $1$ and codimension $d$ if, and only if, the following hold
	\begin{enumerate}
		\item[\textnormal{($B_d$)}] $0 = f(x_*) = \mathcal{B}_1(x_*) = \cdots = \mathcal{B}_{d,i_1\cdots i_{d-1}}(x_*)$ for all possible choices of $(d-1)$-tuples $(i_1,\ldots,i_{d-1}) \in \{1,\ldots,n\}^{d-1}$;
		\item[\textnormal{($N_d$)}] There is one $d$-tuple $(i'_1,\ldots,i'_{d}) \in \{1,\ldots,n\}^{d}$ for which $\mathcal{B}_{d+1,i'_1\cdots i'_{d}}(x_*) \neq 0$.
	\end{enumerate}
\end{lemma}

The number of calculations involved in \Cref{thm:lemmagermUC1} can be drastically reduced if every choice of $n-1$ columns of $Df(x_*)$ is a linearly independent set in $\R^n$. This can be equivalently stated in terms of the spark of  a matrix by $\text{spark}(Df(x_*)) = n$. In that case, the following result holds.
\begin{lemma}[\cite{Jeffrey_2026}, Lemma 4.2] \label{thm:lemmagermUC2}
	$f:(\R^n,x_*) \to (\R^n,0)$ is the germ of an $n$-dimensional underlying catastrophe of corank $1$ and codimension $d$ if:
	\begin{enumerate}
		\item[\textnormal{($S$)}] $\textnormal{spark}(Df(x_*)) = n$;
		\item[\textnormal{($B_d$)}] $0 = f(x_*) = \mathcal{B}_1(x_*) = \cdots = \mathcal{B}_{d,i_1\cdots i_{d-1}}(x_*)$ for a choice of $(i_1,\ldots,i_{d-1}) \in \{1,\ldots,n\}^{d-1}$;
		\item[\textnormal{($N_d$)}] There is one $d$-tuple $(i'_1,\ldots,i'_{d}) \in \{1,\ldots,n\}^{d}$ for which $\mathcal{B}_{d+1,i'_1\cdots i'_{d}}(x_*) \neq 0$.
	\end{enumerate}
\end{lemma}

In order to apply \Cref{thm:mainA}, one has to verify that the family $\Delta_l^{(0)}$ is $\mathcal{K}$-equivalent to $\mathcal{C}^n_{1^d}$, not only its singular germ. This requires a new set of recursively defined determinants, which take into account the role of the parameters in the family. Let $F:(\R^n \times \R^d,(x_*,\mu_*)) \to (\R^n,0)$ be a given family and, for each $d \in \N$ and each $d$-tuple $(i_1, i_2, \ldots, i_d)$ of numbers in $\{1,\ldots,n\}$, define the quantities $\mathcal{G}_{k,i_1\cdots i_{k-1}}$, recursively for $k \in \{1,\ldots,d+1\}$, as
\begin{equation}
	\begin{aligned}
		\mathcal{G}_1(x,\mu) &= \left| \frac{\p (f_1,\ldots,f_n,\mathcal{B}_1)}{\p (x_1,\ldots x_n,\mu_1)} \right|(x,\mu), \\
		\mathcal{G}_{k,i_1\cdots i_{k-1}}(x,\mu) &= \left| \frac{\p (f_1,\ldots,f_n,\mathcal{B}_1, \mathcal{B}_{2,i_1},\ldots, \mathcal{B}_{d,i_1\cdots i_{d-1}})}{\p (x_1,\ldots x_n,\mu_1,\mu_2,\ldots,\mu_d)} \right|(x,\mu).
	\end{aligned}
\end{equation}

The following result simplifies the verification of the hypotheses of \Cref{thm:mainA}.
\begin{lemma}[\cite{Jeffrey_2026}, Lemma 4.4]
	Let $F:(\R^n \times \R^d,(x_*,\mu_*)) \to (\R^n,0)$ be a family whose critical germ $f:x \mapsto F(x,\mu_*)$ is the germ of an underlying catastrophe of corank 1 and codimension $d$. If the following conditions hold:
	\begin{enumerate}
		\item[\textnormal{($S$)}] $\textnormal{spark}(Df(x_*)) = n$;
		\item[\textnormal{($G_d$)}] $\mathcal{G}_{d,i_1\cdots i_{d-1}}(x_*,\mu_*)\neq 0$ for every choice of $(i_1,\ldots,i_{d-1}) \in \{1,\ldots,n\}^{d-1}$,
	\end{enumerate}
	then $F$ is $\mathcal{K}$-equivalent at $(x_*,\mu_*)$ to the family $\mathcal{C}^n_{1^d}(z,\lambda)$ at $(0,0)$.
\end{lemma}
\noindent Therefore, when applying \Cref{thm:mainA} to a given family $F$, instead of showing $\mathcal{K}$-equivalence with $\mathcal{C}^n_{1^d}$, one can alternatively verify whether $F$ satisfies ($S$), ($B_d$), ($N_d$) and ($G_d$).

\subsection{Versality}
One more notion that will be necessary to prove \Cref{thm:mainA} is that of $\mathcal{K}$-versality, i.e., versality with respect to $\mathcal{K}$-equivalence. Essentially, a family is a versal unfolding of its critical germ if it carries all the necessary information on how a singularity can change under perturbations. This is formalized by the notion of induced families.
\begin{definition}
	The family $h^*F:(\R^n \times \R^k, (x_*,\xi_*)) \to (\R^n,0)$ induced from the family $F:(\R^n \times \R^d, (x_*,\lambda_*)) \to (\R^n,0)$ by the parameter-map $h:(\R^{k},\xi_*) \to (\R^d,\lambda_*)$ is the one given by the function
	\begin{equation}
		h^*F(x,\xi) = F(x, h(\xi)).
	\end{equation}
\end{definition}
Fundamentally, $h^*F$ can be seen as a subfamily of $F$ running through the ``slice'' of the parameter space define by $h$. This allows us to define $\mathcal{K}$-versality as the property of having any other family as a subfamily:

\begin{definition}
	A family $F:(\R^n \times \R^d, (x_*,\mu_*)) \to (\R^n,0)$ is said to be a $\mathcal{K}$-versal unfolding of its critical germ $f:x \mapsto F(x,\mu_*)$ if any other unfolding of $f$ is $\mathcal{K}$-equivalent to one induced from $F$ by a suitable parameter-map $h$. 
\end{definition}
\noindent It is a direct consequence of the definition of $\mathcal{K}$-versality that any family that is $\mathcal{K}$-equivalent (at the same base point) to a $\mathcal{K}$-versal unfolding of a germ $f$ is itself a $\mathcal{K}$-versal unfolding of that germ.

In what follows, we present a useful criterion to assess whether an unfolding is $\mathcal{K}$-versal. To do so, we regard the space $\mathcal{E}^n_{n}(x_*)$ of germs $(\R^n,x_*) \to \R^n$ as a vector space over $\R$ and define the extended $\mathcal{K}$-tangent space of a germ.
\begin{definition}
	The extended $\mathcal{K}$-tangent space of $f:(\R^n,x_*) \to (\R^n,0)$ is the linear subspace $T_{\mathcal{K},e} f(x_*)$ of $\mathcal{E}_n^n(x_*)$ whose elements are germs at $x_*$ of functions of the form
	\begin{equation}
		x \mapsto Df(x) v(x) + m(x) f(x),
	\end{equation}
	with $v:(\R^n,x_*) \to \R^n$ and $m:(\R^n,x_*) \to \R^{n \times n}$.
\end{definition}
\noindent The second important subspace of $\mathcal{E}^n_{n}(x_*)$ involved in the criterion is the one spanned by the initial velocities of the family $F(x,\mu)$, i.e., the germs at $x_*$ of the functions
\begin{equation}
	x \mapsto \frac{\p F}{\p \mu_j}(x,\mu_*),
\end{equation}
where $\mu = (\mu_1,\ldots, \mu_d) \in \R^d$. We denote this subspace with an slight abuse of notation by 
\begin{equation}
	\text{span}_\R \left\{\frac{\p F}{\p \mu_1}(x,\mu_*), \ldots, \frac{\p F}{\p \mu_{d}}(x,\mu_*) \right\}
\end{equation}

The criterion for versality can then be stated as follows
\begin{lemma}[\cite{Martinet76,Montaldi2021}] \label{thm:versalcriterion}
	$F:(\R^n \times \R^d, (x_*,\mu_*)) \to (\R^n,0)$ is a $\mathcal{K}$-versal unfolding of its critical germ $f$ if, and only if,
	\begin{equation}
		T_{\mathcal{K},e} f(x_*) +	\textnormal{span}_\R \left\{\frac{\p F}{\p \mu_1}(x,\mu_*), \ldots, \frac{\p F}{\p \mu_{d}}(x,\mu_*) \right\} = \mathcal{E}_n^n(x_*).
	\end{equation}
\end{lemma}
\noindent \Cref{thm:versalcriterion} guarantees that the minimum number of parameters necessary for a $\mathcal{K}$-versal unfolding of a germ $f$ at $x_*$ is the dimension of the quotient $\mathcal{E}_n^n(x_*) /  T_{\mathcal{K},e} f(x_*)$. If this number, known as the codimension of $f$ and denoted by $\text{codim}_{x_*}(f)$, is finite, then a $\mathcal{K}$-versal unfolding with exactly $\text{codim}_{x_*}(f)$ parameters is said to be $\mathcal{K}$-universal. The result below follows easily from \Cref{thm:versalcriterion}.

\begin{lemma} \label{thm:lemmakuniversality}
	If $F:(\R^n \times \R^d, (x_*,\mu_*)) \to (\R^n,0)$ is a $\mathcal{K}$-universal unfolding of $f:(\R^n,x_*) \to (\R^n,0)$, then $\dim \textnormal{span}_\R \left\{\frac{\p F}{\p \mu_1}(x,\mu_*), \ldots, \frac{\p F}{\p \mu_{d}}(x,\mu_*) \right\} = d$ and 
	\begin{equation}
		T_{\mathcal{K},e} f(x_*) \oplus	\textnormal{span}_\R \left\{\frac{\p F}{\p \mu_1}(x,\mu_*), \ldots, \frac{\p F}{\p \mu_{d}}(x,\mu_*) \right\} = \mathcal{E}_n^n(x_*).
	\end{equation}
\end{lemma}
 
The last result we will need concerning $\mathcal{K}$-versality is its invariance with respect to $\mathcal{K}$-equivalence.
\begin{lemma}\label{thm:lemmakversalinvariant}
 	Let $F:(\R^n \times \R^d, (x_*,\lambda_*)) \to (\R^n,0)$ and $G:(\R^n \times \R^d, (x'_*,\lambda'_*)) \to (\R^n,0)$ be $\mathcal{K}$-equivalent families such that $G$ is a $\mathcal{K}$-versal (resp. $\mathcal{K}$-universal) unfolding of its critical germ. Then, $F$ is a $\mathcal{K}$-versal (resp. $\mathcal{K}$-universal) unfolding of its critical germ.
\end{lemma}
\begin{proof}
	Let $\tilde{F}:(\R^n \times \R^k, (x_*,\xi_*)) \to (\R^n,0)$ be an unfolding of the critical germ $f$ of $F$ and assume $G$ is $\mathcal{K}$-versal. We will show that $\tilde{F}$ is $\mathcal{K}$-equivalent to an unfolding induced from $F$, proving $F$ is $\mathcal{K}$-versal. For convenience, we will denote $\mathcal{K}$-equivalence by $\sim$.
	 
	It follows from $F \sim G$ that 
	\begin{equation} \label{eq:lemmakversal1}
		G(x,\lambda) = Q(x,\lambda) F(\phi_\lambda(x),\zeta(\lambda)),
	\end{equation} with $Q(x,\lambda) \in  \text{GL}_n(\R)$, $\zeta(\lambda_*') = \lambda_*$, and $\phi_\lambda$ locally invertible for each $\lambda$ close to $\lambda'_*$. In particular, the critical germ of $G$ is $g(x) = Q(x,\lambda'_*) F(\phi_{\lambda'_*}(x),\zeta(\lambda_*'))$. 
	
	Define the $k$-parameter unfolding $\tilde{G}$ of $g$ by $$\tilde{G}(x,\xi) = Q(x,\lambda'_*) \tilde{F}(\phi_{\lambda_*'}(x),\xi),$$ which is immediately seen to be $\mathcal{K}$-equivalent as a family to $\tilde{F}$. Because $G$ is $\mathcal{K}$-versal, there is also $h:(\R^k,\xi_*) \to (\R^d,\lambda'_*)$ such that $\tilde{G}$ is $\mathcal{K}$-equivalent to $h^*G$. Hence, letting $\sim$ denote $\mathcal{K}$-equivalence, we have $\tilde{F} \sim \tilde{G} \sim h^*G$. Finally, it is easy to see from \eqref{eq:lemmakversal1} that $h^*G \sim (\zeta \circ h)^*F$, so that $F$ is $\mathcal{K}$-versal. If $G$ is $\mathcal{K}$-universal, so is $F$ due to the number of parameters being equal for both families.
\end{proof}

\subsection{The Characterization Lemma}

In this section, we state an auxiliary result that will be crucial in the proof of \Cref{thm:mainA}. It provides sufficient conditions, stated in terms of $\mathcal{K}$-equivalence and properties of eigenvalues, for a family of maps to be topologically equivalent to a saddle suspension of \eqref{eq:topcanfamily}. Its proof can be found in \cite{Jeffrey_2026}.

\begin{lemma} [\cite{Jeffrey_2026}, Theorem 2.2] \label{thm:lemmanonlinearity}
	Let the smooth germ $P:(\R^n \times \R^d,(x_*,\mu_*)) \to (\R^n,x_*)$ be such that
	\begin{enumerate}
		\item $F(x,\mu) := P(x,\mu) - x$ is $\mathcal{K}$-equivalent at $(x_*,\mu_*)$ to $\mathcal{C}^n_{1^d}(z,\lambda)$ at $(0,0)$;
		\item $\frac{\p P}{\p x}(x_*,\mu_*)$ has one simple eigenvalue equal to $1$, all others not lying on the unit circle.	
	\end{enumerate}
	Also, let $n_s$ and $n_u$ be the number (counting algebraic multiplicity) of eigenvalues of $\frac{\p P}{\p x}(x_*,\mu_*)$ lying, respectively, inside and outside the unit circle. Then, $P$ is topologically equivalent near its base-point $(x_*,\mu_*)$ to the $(n_s,n_u,+,+)$-saddle suspension near $(0,0)$ of one of the two $d$-parameter, one-dimensional family of maps given by
	\begin{equation}
		(y,\alpha) \mapsto y \pm y^{d+1} + \alpha_{d-1} z^{d-1} + \ldots + \alpha_1 y + \alpha_0.
	\end{equation}
\end{lemma}

\section{Proof of \Cref{thm:mainA}}

Without loss of generality, we assume that $(x_*,\mu_*) = (0,0)$, which can always be achieved by translation. We will verify that, for fixed values of $\e$ close to zero, the family $(x,\mu) \mapsto \Delta_l(x,\mu,\e)$ centered at $(0,0)$ satisfies the hypotheses of \Cref{thm:lemmanonlinearity}. Hence, the same will occur for the family $(x,\mu) \mapsto \e^l \Delta_\ell(x,\mu,\e)$, and an application of this theorem will finish the proof.

By hypothesis, the guiding family is $\mathcal{K}$-equivalent to $\mathcal{C}^n_{1^d}(z,\lambda)$, which is a $\mathcal{K}$-universal unfolding of the singularity $(z_1,z_2) \mapsto (z_1^{d+1},z_2)$ at $z=(z_1,z_2)=0 \in \R \times \R^{n-1}$. In particular, the guiding family $(x,\mu) \mapsto \Delta_l^{(0)}(x,\mu)$ is also a $\mathcal{K}$-universal unfolding of the singularity $x \mapsto \Delta^{(0)}_l(x,0)$ at $x=0$ by \Cref{thm:lemmakversalinvariant}. 
Hence, $\mathcal{K}$-versality implies that there are $Q(x,\mu,\e) \in \R^{n \times n}$, $h(\mu,\e) \in \R^d$, and $\phi(x,\mu,\e) \in \R^n$ such that $Q(x,0,0) = I_n$, $h(0,0) =0$, $\phi(x,0,0) = x$, and 
\begin{equation} \label{eq:proofthmA-DeltaDelta0}
	\Delta_l(x,\mu,\e) = Q(x,\mu,\e) \, \Delta_l^{(0)}(\phi(x,\mu,\e),h(\mu,\e)).
\end{equation} 

Taking \eqref{eq:statementexpansiondeltal} into account, it is easy to see that $\Delta_l(x,\mu,0) = \Delta_l^{(0)}(x,\mu)$. Thus, \eqref{eq:proofthmA-DeltaDelta0} yields the identity $\Delta_l^{(0)}(x,\mu) = Q(x,\mu) \, \Delta_l^{(0)}(\phi(x,\mu,0),h(\mu,0)).$ Differentiating it with respect to $\mu$ for $\mu=0$ and rearranging, we obtain
\begin{equation} \label{eq:proofthmA-identity1}
	\frac{\p \Delta_l^{(0)}}{\p \mu}(x,0) \left(I_d - \frac{\p h}{\p \mu}(0,0) \right)= \frac{\p Q}{\p \mu}(x,0,0) \, \Delta_l^{(0)}(x,0) +  \frac{\p \Delta_l^{(0)}}{\p x}(x,0) \, \frac{\p \phi}{\p \mu}(x,0,0) .
\end{equation} 

On the one hand, each column of the matrix on left-hand side of \eqref{eq:proofthmA-identity1} is easily seen to be in the set 
\begin{equation}
	\text{span}_\R \left\{\frac{\p \Delta_l^{(0)}}{\p \mu_1}(x,0), \ldots, \frac{\p \Delta_l^{(0)}}{\p \mu_{d}}(x,0) \right\},
\end{equation}
whose generators are linearly independent on account of $\mathcal{K}$-universality. Notably, this linear independence ensures that $\frac{\p \Delta_l^{(0)}}{\p \mu}(0,0)$ is invertible. On the other hand, each column of the matrix on the right-hand side of the same identity is in the extended tangent space $T_{\mathcal{K},e} \Delta_l^{(0)}$. Therefore, by \Cref{thm:lemmakuniversality}, it follows that both sides vanish identically. 

Now, because the left-hand side of \eqref{eq:proofthmA-identity1} vanishes, we obtain
\begin{equation}
	\frac{\p h}{\p \mu}(0,0) = I_d.
\end{equation}
Since $h(0,0)=0$, the Implicit Function Theorem provides smooth $\mu_S(\e)$ such that $\mu_S(0) = 0$ and $h (\mu_S(\e),\e) =0$ for $\e$ close to zero. The same theorem provides smooth $x_S(\e)$ such that $x_S(0) =0$ and $\phi(x_S(\e),\mu_S(\e),\e) = 0$.

Observe that 
\begin{equation}
	\Delta_l(x_S(\e),\mu_S(\e),\e) = Q(x_S(\e),\mu_S(\e),\e) \, \Delta_l^{(0)}(0,0) =0.
\end{equation}
We will prove that the family $(x,\mu) \mapsto \Delta_l(x,\mu,\e)$ at $(x_S(\e),\mu_S(\e))$ is $\mathcal{K}$-equivalent to the guiding family $(x,\mu) \mapsto \Delta_l^{(0)}(x,\mu)$ at $(0,0)$. Define $Q_\e (x,\mu) : = Q(x,\mu,\e)$, $\phi_\e (x,\mu) = \phi(x,\mu,\e)$, and $h_\e(\mu) := h(\mu,\e)$. By construction, $h_\e (\mu_S(\e))=0$, $\phi_\e(x_S(\e),\mu_S(\e)) = 0$, and 
\begin{equation}  \label{eq:proofthmA-DeltaDelta0-2}
	\Delta_l(x,\mu,\e) = Q_\e(x,\mu) \, \Delta_l^{(0)}(\phi_\e(x,\mu),h_\e(\mu)).
\end{equation} 
All that remains to prove $\mathcal{K}$-equivalence of the two families is to show that, for $\e$ close to zero, $Q_\e(x,\mu)$ is locally invertible and $(\phi_\e(x,\mu),h_\e(\mu))$ is a local diffeomorphism near $(x_S(\e),\mu_S(\e))$. The first property follows from the identity $Q(x,0,0) = I_n$, and the second from $\frac{\p \phi}{\p x}(x,0,0) = I_n$ and $\frac{\p h}{\p \mu}(0,0) = I_d$.

By transitivity, we conclude that the family $(x,\mu) \mapsto \Delta_l(x,\mu,\e)$ at $(x_S(\e),\mu_S(\e))$ is $\mathcal{K}$-equivalent to the family $\mathcal{C}^n_{1^d}(z,\lambda)$ at $(0,0)$. Thus, the first hypothesis of \Cref{thm:lemmanonlinearity} is satisfied. In order to show that its second hypothesis also holds, we investigate the eigenvalues of $\frac{\p \Pi}{\p x}$.

On the one hand, it follows from \eqref{eq:proofthmA-DeltaDelta0-2} that
\begin{equation}
	\frac{\p \Delta_l}{\p x}(x_S(\e),\mu_S(\e),\e)=  Q_\e(x_S(\e),\mu_S(\e)) \frac{\p \Delta^{(0)}_l}{\p x} (0,0) \frac{\p \phi_\e}{\p x}(x_S(\e),\mu_S(\e)).
\end{equation}
Hence, taking the determinant and both sides and considering that $$\det \left(\frac{\p \Delta_l^{0}}{\p x}(0,0)\right) =0,$$ it follows that $\frac{\p \Delta_l}{\p x}(x_S(\e),\mu_S(\e),\e)$ has zero as eigenvalue. On the other hand, \Cref{thm:maxnumberEV} guarantees that this eigenvalue must be simple and that all others have non-zero real parts. Hence, it follows from \eqref{eq:EVofPi} that the second hypothesis of \Cref{thm:lemmanonlinearity} is valid, and the proof is concluded by simply applying it.

\section{Preliminaries for the proof of \Cref{thm:mainC}}

\subsection{Transversal Neimark-Sacker points without strong resonances} \label{sec:TNSP}
Similarly to what has been done in \cref{sec:StatementNS}, we assign a name to one-parameter families $P(x,\mu)$, this time of diffeomorphisms on $\R^n$, $n\geq 2$, satisfying specific properties at a fixed-point $(x_*,\mu_*)$. Suppose, then, that $P(x_*,\mu_*) = x_*$. The first relevant assumption is

\begin{hypothesis}[$N-S_0$]
	$\frac{\p P}{\p x}(x_*,\mu_*)$ has exactly one pair of conjugated complex unitary eigenvalues $ e^{\pm i \theta_0}$, $\theta_0>0$, all others not lying on the unit circle. Moreover, $e^{ik \theta_0} \neq 1$ for $k\in\{1,2,3,4\}$.
\end{hypothesis}

Assuming that ($N-S_0$) holds, we can apply the Implicit Function Theorem to obtain a unique curve $\xi(\mu)$ defined for values of $\mu$ near $\mu_*$ such that $P(\xi(\mu),\mu) =\xi(\mu) $. \Cref{thm:smoothEV} ensures that, for $\mu$ in a neighbourhood of $\mu_*$, the matrix $\frac{\p P}{\p x}(\xi(\mu),\mu)$ must have a pair of conjugated complex eigenvalues $r(\mu) \,e^{i \theta(\mu)}$ such that $r(\mu_*)=1$ and $\theta(\mu_*)=\theta_0$, all others not lying on the unit circle. The second hypothesis, $(T')$, is once more concerned with transversality. 

\begin{hypothesis}[$T'$] \label{hypothesish} $r'(\mu_*) \neq 0$. 
\end{hypothesis}

As before, we name families satisfying the aforementioned hypotheses for convenience.

\begin{definition} \label{def:NSpoints}
	Any family $P$ satisfying $(N-S_0)$ is said to have a \textbf{Neimark-Sacker point} without strong resonances at $(x,\mu)=(x_*,\mu_*)$. If ($N-S_0$) and $(T')$ are satisfied by $P$, we say that it has \textbf{transversal Neimark-Sacker point} without strong resonances at $(x,\mu)=(x_*,\mu_*)$.
\end{definition}
		
\subsection{The first Lyapunov coefficient and generic families} \label{sec:FLC}
We briefly present the concept of the first Lyapunov coefficient for the Hopf and Neimark-Sacker bifurcations, as it is necessary to properly state the non-degeneracy conditions that ensure those bifurcations occur.

\subsubsection{The case of the Hopf bifurcation} \label{sec:FLCH}
We will not make use of any of the dynamical properties of the Hopf bifrucation directly, but we mention that its main feature is the bifurcation of a limit cycle from an equilibrium point due to a change in its stability. This remark already provides a nice point of comparison with the Neimark-Sacker bifurcation that we introduce next, but a more detailed description can be found, for instance, in \cite{Kuznetsov2023,marsden1976hopf}. 

As mentioned in \Cref{sec:StatementNS}, the nondegeneracy condition that dictates whether a family having a transversal Hopf point undergoes a Hopf bifurcation depends on the first Lyapunov coefficient $\ell_1$.  In this section, we provide a formula for this quantity and state the conditions upon which a Hopf bifurcation occurs.

Let $\dot x = f(x,\mu)$ be a family of differential equations having a Hopf point at $(x_*,\mu_*)$. Since $\ell_1$ is determined by looking only at the critical value $\mu=\mu_*$, we restrict our attention to $f_* :x \mapsto f(x,\mu_*)$. Set $A:= Df_*(x_*)$, $B:=D^2f_*(x_*)$, and $C:=D^3f_*(x_*)$, which are linear, bilinear and trilinear functions in $\R^n$, respectively.

Let $\pm i\omega_0$ be the two simple purely imaginary eigenvalues of $A$ and take a complex eigenvector $\bq \in \mathbb{C}^n$ associated to $i \omega_0$, so that $\overline{\bq}$ is an eigenvector associated to $-i\omega_0$. The transpose $A^T$ also has $\pm i \omega_0$ as eigenvalues, and we take $\bp$ to be an eigenvector associated to $i \omega_0$ such that $\langle \bp ,\bq \rangle = 1$.

The formula for $\ell_1$ (see \cite[Section 5.4]{Kuznetsov2023}) is

\begin{align}\label{eq:formulal1}
	\ell_1 = \frac{1}{2 \omega_0} \operatorname{Re} \left\langle \bp, W(\bq) \right \rangle,
\end{align}
where
\begin{align}
	W(\bq) = C(\bq,\bq,\overline{\bq} ) - 2 B(\bq, A^{-1} B(\bq,\overline{\bq})) + B(\overline{\bq}, (2i\omega_0I_n - A)^{-1}B(\bq,\bq)).
\end{align}

In our nomenclature, the classic result concerning generic families that undergo the Hopf bifurcation can be restated as follows.
\begin{theorem} [\cite{Kuznetsov2023}, Theorem 3.4]\label{thm:Hopf}
	Any family having a transversal Hopf point for which $\ell_1\neq0$ undergoes a 
	Hopf bifurcation.
\end{theorem} 
\noindent Accordingly, we define a generic Hopf family as one satisfying the conditions of the theorem above.
\begin{definition} \label{def:genHopf}
	A family $\dot x =f(x,\mu)$ of differential equations having a transversal Hopf point at $(x_*,\mu_*)$ for which $\ell_1 \neq0$ is said to be a generic Hopf family at $(x_*,\mu_*)$.
\end{definition}

\subsubsection{The case of the Neimark-Sacker bifurcation}\label{sec:FLCNS}
A generic one-parameter family of diffeomorphisms having a transversal Neimark-Sacker point without strong resonances undergoes a specific bifurcation, opportunely known as the ``Neimark-Sacker'' bifurcation (see \cite{Kuznetsov2023,Neimark1959,Sacker1964}). It is usually considered a parallel to the Hopf bifurcation in the case of maps, since its main feature is the bifurcation of a locally unique invariant closed curve from a fixed-point. Therefore, it is also called the Hopf bifurcation for maps in some references (see e.g. \cite{Guckenheimer:1983:NO}).

The non-degeneracy condition that ensures this bifurcation occurs is stated in terms of a quantity that is also known as the first Lyapunov coefficient. To distinguish it from $\ell_1$, we will denote it by $\mathcal{L}_1$. Without delving into the particulars of how it is defined, we will make use of a formula provided in \cite[Section 5.4]{Kuznetsov2023} for the calculation of $\mathcal{L}_1$. 

Let $P(x,\mu)$ be a family of diffeomorphisms having a Neimark-Sacker point at $(x_*,\mu_*)$. Since $\mathcal{L}_1$ also depends only on the map corresponding to the critical value $\mu=\mu_*$ of the parameter, we restrict our attention to $P_* :x \mapsto P(x,\mu_*)$. As in for the Hopf bifurcation, set $\mathcal{A}:= DP_*(x_*)$, $\mathcal{B}:=D^2P_*(x_*)$, and $\mathcal{C}:=D^3P_*(x_*)$---again linear, bilinear and trilinear functions in $\R^n$, respectively.

Let $\eta = e^{i \theta_0}$ and its conjugate be the two simple unitary eigenvalues of $\mathcal{A}$ and take a complex eigenvector $\bq \in \mathbb{C}^n$ associated to $\eta$. It is then immediate that $\overline{\bq}$ is an eigenvector associated to $\overline{\eta}$. Moreover, the transpose of $\mathcal{A}$ also has $\eta$ and $\overline{\eta}$ as eigenvalues, so that we can take $\bp$ to be an eigenvector of $\mathcal{A}^T$ associated to $\overline{\eta}$. Rescaling $\bq$ and $\bp$, we can ensure that $\langle \bp ,\bq \rangle = 1$, where $\langle \cdot, \cdot \rangle$ is the standard inner product in $\mathbb{C}^n$.

The formula for the calculation of $\mathcal{L}_1$ is
\begin{align} \label{eq:formulaL1}
	\mathcal{L}_1 = \frac{1}{2} \operatorname{Re} \left(e^{-i\theta_0}\left\langle\bp, \mathcal{W}(\bq) \right\rangle \right),
\end{align}
where 
\begin{align}
	\mathcal{W}(\bq) =  \mathcal{C}(\bq,\bq,\overline{\bq}) + 2 \mathcal{B}(\bq, (I_n -\mathcal{A})^{-1} \mathcal{B}(\bq,\overline{\bq})) + \mathcal{B}(\overline{\bq},(e^{2i\theta_0}I_n - \mathcal{A})^{-1}\mathcal{B}(\bq,\bq) )
\end{align}

The counterpart to \Cref{thm:Hopf} concerning the Neimark-Sacker bifurcation can now be restated as follows
\begin{theorem} [\cite{Kuznetsov2023}, Theorem 4.6] \label{thm:NS}
	Any family $P$ having a transversal Neimark-Sacker point without strong resonances for which $\mathcal{L}_1\neq0$ undergoes a Neimark-Sacker bifurcation, i.e, a unique invariant closed curve bifurcates from the singular point $x_*$ as the parameter crosses its critical value $\mu_*$.
\end{theorem}

As before, a family satisfying the hypotheses of theorem above is assigned a name for convenience.
\begin{definition} \label{def:genNS}
	A family $\Pi(x,\mu)$ of diffeomorphisms having a transversal Neimark-Sacker point without strong resonances at $(x_*,\mu_*)$ for which $\mathcal{L}_1\neq0$ is said to be a generic Neimark-Sacker family at $(x_*,\mu_*)$.
\end{definition}

\section{Proof of Theorem \ref{thm:mainC}}
We assume that $\Delta_l^{(0)}(x,\mu)$ has a transversal Hopf point $(x_*,\mu_*)$ with degenerate eigenvalues $\pm i \omega_0$, $\omega_0>0$. We also assume that $\ell_{1,N}^{\text{tr:}k} \neq 0$ for some $N \in \{0,1,\ldots,m-1\}$. We will show that, for sufficiently small values of $\e$, the family $(x,\mu) \mapsto \Pi(x,\mu,\e)$ is a generic Neimark-Sacker family at $(\tilde{x}(\e),\tilde{\mu}(\e))$ as described in \Cref{def:genNS}, allowing us to apply \Cref{thm:NS}.

This section is divided in 5 subsections dealing with different aspects of the proof.
\subsection{Continuation of a transversal Hopf point of the normalized displacement family} \label{sec:ContinuationHopf}

We follow the notation of \Cref{sec:StatementNS}, representing the curve of singularities  associated to the transversal Hopf point by $\xi_0$---i.e., $\xi_0$ is such that $\Delta_l(\xi_0(\mu),\mu,0) =0 $. The pair of associated conjugated complex eigenvalues is accordingly labeled $\alpha_0(\mu) \pm i \beta_0(\mu)$, so that $\alpha_0(\mu_*)=0$, $\beta_0(\mu_*)=\omega_0>0$, and $\alpha_0'(\mu_*)>0$. 

Since $\frac{\p \Delta_l}{\p x}(x_*,\mu_*,0) = \frac{\p \Delta_l^{(0)}}{\p x}(x_*,\mu_*)$ is invertible, we can apply the Implicit Function Theorem to $\Delta_l$ and obtain $\xi(\mu,\e)$ such that $\Delta_l(\xi(\mu,\e),\mu,\e)=0$. Local uniqueness of the functions provided by this theorem also implies that $\xi(\mu,0) = \xi_0(\mu)$. 

Furthermore, smoothness of simple eigenpairs (see \Cref{thm:smoothEV}) allows us to define $\lambda(x,\mu,\e) = \alpha(x,\mu,\e) + i \beta(x,\mu,\e)$ and $\bq(x,\mu,\e)$ near $(x_*,\mu_*,0)$ such that $\alpha(\xi_0(\mu),\mu,0) =\alpha_0(\mu)$, $\beta(\xi_0(\mu),\mu,0) = \beta_0(\mu)$, and $\frac{\p \Delta_l}{\p x} (x,\mu,\e)$ has $\lambda(x,\mu,\e)$ as a simple eigenvalue associated to the eigenvector $\bq(x,\mu,\e)$. The complex conjugate pair $(\overline{\lambda}(x,\mu,\e),\overline{\bq}(x,\mu,\e))$ also has to be a simple eigenpair because $\frac{\p \Delta_l}{\p x}(x,\mu,\e)$---hence also its characteristic polynomial---only has real coefficients. For completeness, we also define $\bp(x,\mu,\e)$ using \Cref{thm:smoothEV} as the eigenvector of the transpose of $\frac{\p \Delta_l}{\p x} (x,\mu,\e)$ associated to $\lambda(x,\mu,\e)$ satisfying the normalization condition $\langle \bp(x,\mu,\e), \bq(x,\mu,\e) \rangle = 1$

Henceforth, the symbols $\lambda$, $\alpha$, $\beta$, $\bq$, $\bp$, and $\xi$ will be reserved for the functions above.

\begin{lemma}\label{thm:deltalhopfpoint}
	If $(x,\mu)\mapsto \Delta_l^{(0)}(x,\mu)$ has a transversal Hopf point at $(x_*,\mu_*)$, there are smooth $x_H(\e)$, $\mu_H(\e)$ such that $x_H(0)=x_*$, $\mu_H(0)=\mu_*$, and $(x,\mu)\mapsto \Delta_l(x,\mu,\e)$ has a locally unique transversal Hopf point at $(x,\mu)=(x_H(\e),\mu_H(\e))$ for each small $\e$ fixed.	
\end{lemma}
\begin{proof}		
	Define $\alpha_\xi(\mu,\e): =\alpha(\xi(\mu,\e),\mu,\e) \in \R$. Since $\alpha_\xi(\mu,0) = \alpha (\xi(\mu,0),\mu,0) = \alpha_0(\mu)$, it follows that
	\begin{align}
		0 \neq \alpha_0'(\mu_*) = \frac{\p \alpha_\xi}{\p \mu}(\mu_*,0) =  \frac{\p \alpha}{\p x}(x_*,\mu_*,0) \xi_0'(\mu_*) + \frac{\p \alpha}{\p \mu}(x_*,\mu_*,0). 
	\end{align}
	In particular, a second application of the Implicit Function Theorem ensures that there is $\mu_H(\e)$ such that $\mu_H(0)=\mu_*$ and $\alpha_\xi(\mu_H(\e),\e)=0$. From continuity, it is also clear that $\beta(\xi(\mu(\e),\e),\mu(\e),\e) \neq 0$ for sufficiently small $\e$.
	
	Define $x_H(\e):=\xi(\mu_H(\e),\e)$, so that $\Delta_l(x_H(\e),\mu(\e),\e) =0$. We have shown that the matrix $\frac{\p \Delta_l}{\p x}(x_H(\e),\mu(\e),\e)$ has a pair of conjugated purely imaginary eigenvalues given by $\pm \beta(x_H(\e),\mu_H(\e),\e)$. We claim that those are the only purely imaginary eigenvalues of that matrix for $\e$ in a sufficiently small neighborhood of zero.
	
	In fact, \Cref{thm:lemmaKato} ensures that each eigenvalue of $ \frac{\p \Delta_l}{\p x}(x_H(\e),\mu_H(\e),\e)$ can be seen as a continuous function of $\e$. Thus, any eigenvalue $\gamma(\e)$ of this matrix that is purely imaginary for each $\e \neq 0$ small must also be so at $\e=0$. Taking into account that $\pm i\omega_0$ are the only eigenvalues of $\frac{\p \Delta_l}{\p x}(x_*,\mu_*,0)$ with real part equal to zero, it follows that $|\gamma(0)| = \omega_0$. Then, $\gamma(\e)$ must be equal either to $\lambda(x_H(\e),\mu_H(\e),\e)$ or to its conjugate by the uniqueness properties of \Cref{thm:smoothEV}.
	
	Therefore, $(x_H(\e),\mu_H(\e))$ is a Hopf point for sufficiently small $\e$. 
	To see that it is also transversal, it suffices to observe that
	\begin{align}
		\frac{\p \alpha_\xi}{\p \mu}(\mu,\e)\big|_{\mu = \mu_H(\e)} = \frac{\p \alpha}{\p x}(x_H(\e),\mu_H(\e),\e) \frac{\p \xi}{\p \mu}(\mu_H(\e),\e) + \frac{\p \alpha}{\p \mu}(x_H(\e),\mu_H(\e),\e)
	\end{align}
	is continuous in $\e$ and equal to $\alpha_0'(\mu_*) \neq0$ when $\e=0$. Hence, it must not vanish for small values of $\e$.
\end{proof}
From now on, we reserve the notation $(x_H(\e),\mu_H(\e))$ for the continuation of Hopf points obtained in \Cref{thm:deltalhopfpoint}. For convenience, we also define $\omega_\e := \beta(x_H(\e),\mu_H(\e),\e)$, the absolute value of the purely imaginary eigenvalue of $\frac{\p \Delta_l}{\p x}(x_H(\e),\mu_H(\e),\e)$ that is a smooth continuation of the simple eigenvalue $i \omega_0$ of $\frac{\p \Delta_l}{\p x}(x_*,\mu_*,0)$ satisfying $\omega_0>0$.
		
\subsection{Transversal Neimark-Sacker points for $\Pi$} \label{sec:ContinuationNS}	
We prove that the Hopf points found in \Cref{thm:deltalhopfpoint} can be used to find Neimark-Sacker points of $(x,\mu) \mapsto \Pi(x,\mu,\e)$ for small fixed values of $\e\neq0$.	
		\begin{lemma}\label{thmNH->NS}
			If $(x,\mu) \mapsto \Delta^{(0)}_l(x,\mu)$ has a transversal Hopf point $(x_*,\mu_*)$, then, for each small $\e\neq0$, the family $(x,\mu) \mapsto \Pi(x,\mu,\e)$ has a transversal Neimark-Sacker point without strong resonances given by a smooth pair of functions $(\tilde{x}(\e),\tilde{\mu}(\e)) \in \R^n \times \R$. Moreover, the pair of complex conjugate eigenvalues $(\eta_\e,\overline{\eta}_\e)$ of $\frac{\p \Pi}{\p x}(\tilde{x}(\e),\tilde{\mu}(\e),\e)$ on the unit circle satisfy
			\begin{align}
				\eta_\e = 1+ \e^l \lambda(\tilde{x}(\e),\tilde{\mu}(\e),\e) = 1+ \e^l (i\omega_0) + \mathcal{O}(\e^{l+1}),
			\end{align}
			where $\pm i \omega_0$, $\omega_0>0$, are the purely imaginary eigenvalues of $\frac{\p \Delta^{(0)}_l}{\p x}(x_*,\mu_*)$. 
		\end{lemma}
		\begin{proof}
			Following \eqref{eq:EVofPi}, define the eigenvalue $\eta(\mu,\e) := 1+ \e^l \, \lambda(\xi(\mu,\e),\mu,\e)$ of $\frac{\p \Pi}{\p x}(\xi(\mu,\e),\mu,\e)$. On the one hand, it follows from
			\begin{align}\label{eq:5thmNH->NS}
				|\eta(\mu,\e)|^2 = \eta(\mu,\e) \, \overline{\eta} (\mu,\e) = 1+ 2 \e^l \alpha(\xi(\mu,\e),\mu,\e) + \e^{2l} |\lambda(\xi(\mu,\e),\mu,\e)|^2
			\end{align} 
			that $|\eta(\mu,\e)|=1$ if, and only if, $\e=0$ or $2\alpha(\xi(\mu,\e),\mu,\e) + \e^l|\lambda(\xi(\mu,\e),\mu,\e)|^2=0$. 
			On the other hand, transversality of the Hopf point $(x_H(\e),\mu_H(\e))$ guarantees that
			\begin{align}\label{eq:1thmNH->NS}
				\frac{\p}{\p \mu} \alpha(\xi(\mu,\e),\mu,\e) \Big|_{\mu=\mu(\e)} \neq 0
			\end{align}
			for each $\e$ small. Hence, an application of the Implicit Function Theorem ensures that there is $\tilde{\mu}(\e)$, locally defined near $\e=0$, such that 
			\begin{align}\label{eq:6thmNH->NS}
				2\alpha(\xi(\tilde{\mu}(\e),\e),\tilde{\mu}(\e),\e) + \e^l|\lambda(\xi(\tilde{\mu}(\e),\e),\tilde{\mu}(\e),\e)|^2=0.
			\end{align}

			Define $\tilde{x}(\e) = \xi(\tilde{\mu}(\e),\e)$. Then, $\frac{\p \Pi}{\p x}(\tilde{x}(\e),\tilde{\mu}(\e),\e)$ has two eigenvalues on the unit circle: $\eta_\e: =\eta(\tilde{\mu}(\e),\e)$ and $\overline{\eta}_\e :=\overline{\eta}(\tilde{\mu}(\e),\e)$. Moreover, since
			\begin{align}\label{eq:7thmNH->NS}
				\eta (\tilde{\mu}(\e),\e) = 1 + \e^l \lambda(\tilde{x}(\e),\tilde{\mu}(\e),\e) = 1+ \e^l (i \omega_0) + \mathcal{O}(\e^{l+1}),
			\end{align} 
			it follows that $\eta_\e, \overline{\eta}_\e \notin \{1, e^{i\pi},e^{i\frac{2\pi}{3}},e^{i\frac{\pi}{2}}\}$ for $\e\neq0$ sufficiently small. Also considering hypothesis $(H)$, it follows from \Cref{thm:maxnumberEV} that those are the only eigenvalues on the unit circle for sufficiently small $\e \neq0$. Hence, $\Pi(\cdot,\cdot,\e)$ has a Neimark-Sacker point without strong resonances at $(\tilde{x}(\e),\tilde{\mu}(\e))$. To see that it is transversal, we differentiate \cref{eq:5thmNH->NS} at $(\tilde{\mu}(\e),\e)$, obtaining
			\begin{align}
				\frac{\p }{\p \mu} | \eta(\mu,\e)| \Big|_{\mu=\tilde{\mu}(\e)} = \frac{\e^l}{ |\eta(\tilde{\mu}(\e),\e)|} \left( \frac{\p}{\p \mu} \alpha(\xi(\mu,\e),\mu,\e) \Big|_{\mu=\mu(\e)} + \mathcal{O}(\e^l) \right),
			\end{align}
			which is non-zero for $\e\neq0$ sufficiently small on account of \cref{eq:1thmNH->NS}.
		\end{proof}
	
		Henceforth, we denote by $(\tilde{x}(\e),\tilde{\mu}(\e))$ the transversal Neimark-Sacker points obtained in \Cref{thmNH->NS}. We also denote the pair of complex conjugate eigenvalues of $\frac{\p \Pi}{\p x}(\tilde{x}(\e),\tilde{\mu}(\e),\e)$ on the unit circle by $(\eta_\e,\overline{\eta}_\e)$. In what follows, we establish bounds for the comparison of $x_H(\e)$, $\mu_H(\e)$, and $\omega_\e$ with their counterparts $\tilde{x}(\e)$, $\tilde{\mu}(\e)$, and $\eta_\e$.
		\begin{proposition} \label{thm:mumutilde}
			$\mu_H(\e) - \tilde{\mu}(\e) = \mathcal{O}(\e^l)$.
		\end{proposition}
		\begin{proof}			
			By construction, $\mu_H(\e)$ is the unique smooth function such that $\mu_H(0) = \mu_*$ and
			\begin{align}
				\alpha(\xi(\mu_H(\e),\e),\mu_H(\e),\e) = 0.
			\end{align}
			Hence, denoting the Taylor expansion of $h(\e):=\alpha(\xi(\mu(\e),\e),\mu(\e),\e)$ by
			\begin{align}
				\mathcal{P}_h (\e) = c_1(\mu_H'(0)) \e + \cdots + c_{l-1}(\mu_H'(0),\ldots,\mu_H^{(l-1)}(0)) \e^{l-1} +  \mathcal{O}(\e^{l}),
			\end{align} 
			it follows that the $(l-1)$-tuple $(\mu'_H(0), \ldots, \mu^{(l-1)}_H(0))$ of derivatives of $\mu_H(\e)$ up to $(l-1)$-th order at $\e=0$ is a solution of the system of equations
			\begin{align}\label{eq:thmmumutildesystem}
				\left\{ \begin{array}{l}
					c_1(z_1) = 0, \\
					c_2(z_1,z_2)=0, \\
					\qquad\vdots \\
					c_{l-1}(z_1,\ldots,z_{l-1}) =0.
				\end{array}\right.
			\end{align}
			Uniqueness of $\mu_H$ also guarantees that the solution of \eqref{eq:thmmumutildesystem} is unique.
			
			Moreover, by direct calculation, one can verify that the Taylor expansion of $$\tilde{h}(\e):=	2\alpha(\xi(\tilde{\mu}(\e),\e),\tilde{\mu}(\e),\e) + \e^l|\lambda(\xi(\tilde{\mu}(\e),\e),\tilde{\mu}(\e),\e)|^2$$ must be given by 
			\begin{align}
				\mathcal{P}_{\tilde{h}} (\e) = 2c_0 + 2c_1(\tilde{\mu}_H'(0)) \e + \cdots + 2c_{l-1}(\tilde{\mu}_H'(0),\ldots,\tilde{\mu}_H^{(l-1)}(0)) \e^{l-1} + \mathcal{O}(\e^{l}).
			\end{align} 
			Since we also have $\tilde{h}(\e)=0$ by construction of $\tilde{\mu}_H(\e)$, it follows that $c_0=0$ and the derivatives up to $(l-1)$-th order of $\tilde{\mu}(\e)$ must also satisfy \cref{eq:thmmumutildesystem}. Uniqueness then implies that $\mu_H^{(j)}(0) = \tilde{\mu}^{(j)}(0)$ for $j \in \{1,\ldots,l-1\}$, concluding the proof.
		\end{proof}
		Since $x_H(\e) = \xi (\mu_H(\e),\e)$ and $\tilde{x}(\e) = \xi (\tilde{\mu}(\e),\e)$, a direct consequence of \Cref{thm:mumutilde} is the following.
		\begin{proposition}\label{thm:xxtilde}
			$x_H(\e) - \tilde{x}(\e) = \mathcal{O}(\e^l)$.
		\end{proposition}
		
		Finally, we can establish the bound concerning $\omega_\e$ and $\eta_\e$.
		\begin{lemma} \label{thm:etaomegae}
			$\eta_\e = 1 + \e^l i\omega_\e + \mathcal{O}(\e^{2l}).$
		\end{lemma}
		\begin{proof}
	 		By definition,
			\begin{equation}
				\eta_\e = 1+\e^l \lambda(\tilde{x}(\e),\tilde{\mu}(\e),\e).
			\end{equation}
			Hence, since $\mu(\e) - \tilde{\mu}(\e) = \mathcal{O}(\e^l)$ and $x(\e) - \tilde{x}(\e) = \mathcal{O}(\e^l)$ by \Cref{thm:mumutilde,thm:xxtilde}, one can easily see that
			\begin{equation}
				\eta_\e = 1+\e^l \lambda(x_H(\e),\mu_H(\e),\e) + \mathcal{O}(\e^{2l}).
			\end{equation}
			By construction of $x_H(\e)$ and $\mu_H(\e)$, it follows that $\lambda(x_H(\e),\mu_H(\e),\e) = i\beta(x_H(\e),\mu_H(\e),\e) = i\omega_\e$. This concludes the proof.
		\end{proof}
	
		\subsection{Relationship between first Lyapunov coefficients} \label{sec:ell1L1}
		We have established that transversal Hopf points of $\Delta_l^{(0)}$ imply transversal Neimark-Sacker points of $\Pi$. To prove \Cref{thm:mainC}, we investigate the connection between the first Lyapunov coefficients $\ell_1$ of $\Delta_l$ and $\mathcal{L}_1$ of $\Pi$. To do so, we first introduce the necessary notation.
		
		For each $\e\neq0$, let $\mathcal{L}_1^\e$ denote the first Lyapunov coefficient of the map $$\Pi^*_\e:x \mapsto \Pi(x,\tilde{\mu}(\e),\e)$$ at $x=\tilde{x}(\e)$. Then, we can apply \eqref{eq:formulaL1} to obtain
		\begin{align}  \label{eq:formularL1.2}
			\mathcal{L}^\e_1 = \frac{1}{2} \operatorname{Re} \left(\eta_\e \left\langle\bp_{\e,\Pi}, \mathcal{W}_\e(\bq_{\e,\Pi}) \right\rangle \right),
		\end{align}
		where $\bq_{\e,\Pi}$ and $\bp_{\e,\Pi}$ are the eigenvalues of \Cref{sec:FLCNS} corresponding to $D\Pi^*_\e(\tilde{x}(\e))$. Also, $\mathcal{A}_\e:= D\Pi^*_\e(\tilde{x}(\e))$, $\mathcal{B}_\e:=D^2\Pi^*_\e(\tilde{x}(\e))$, $\mathcal{C}_\e:=D^3\Pi^*_\e(\tilde{x}(\e))$, and
		\begin{align}
			\mathcal{W}_\e(u) =  \mathcal{C}_\e(u,u,\overline{u}) + 2 \mathcal{B}_\e(u, (I_n -\mathcal{A}_\e)^{-1} \mathcal{B}_\e(u,\overline{u})) + \mathcal{B}_\e(\overline{u},(\eta_\e^2 I_n - \mathcal{A}_\e)^{-1}\mathcal{B}_\e(u,u) ).
		\end{align}
		
		On the other hand, define $$\Delta^*_{l,\e}:x \mapsto \Delta_l(x,\mu_H(\e),\e)$$ and let $\ell_1^\e$ denote the first Lyapunov coefficient corresponding to $\dot x = \Delta^*_{l,\e}(x)$ at $x=x_H(\e)$. Applying \eqref{eq:formulal1}, it follows that
		\begin{align} \label{eq:ell1edef}
			\ell^\e_1 = \frac{1}{2\omega_\e} \operatorname{Re}  \left\langle\bp_\e, W_\e(\bq_\e) \right\rangle ,
		\end{align}
		where $\bq_\e$ and $\bp_\e$ are the eigenvalues of \Cref{sec:FLCH} corresponding to  $D\Delta^*_{l,\e}(x_H(\e))$. Also, $A_\e:= D\Delta^*_{l,\e}(x_H(\e))$, $B_\e:=D^2\Delta^*_{l,\e}(x_H(\e))$, $C_\e:=D^3\Delta^*_{l,\e}(x_H(\e))$, and
		\begin{align}\label{eq:definitionW}
			W_\e(u) = C_\e(u,u,\overline{u} ) - 2 B_\e(u, A_\e^{-1} B_\e(u,\overline{u})) + B_\e(\overline{u}, (2\omega_\e I_n - A_\e)^{-1}B_\e(u,u)).
		\end{align}
		
		\begin{lemma}\label{thm:L1ell1}
			The following holds for small $\e\neq0$:
			\begin{align}
				\mathcal{L}_1^\e =  \e^l  \left( \omega_\e \, \ell_1^\e + \mathcal{O}(\e^l)\right).
			\end{align}
		\end{lemma}
		\begin{proof}			
			By \Cref{thm:etaomegae}, we have
			\begin{align}\label{eq:eta_e}
				\eta_\e = 1+ \e^l i \omega_\e + \mathcal{O}(\e^{2l}).
			\end{align}
			In particular, it is easy to see that 
			\begin{align}\label{eq:eta_e^2}
				\eta_\e^2 = 1+ 2 \e^l i \omega_\e + \mathcal{O}(\e^{2l}).
			\end{align}

			Since $\Pi^*_\e(x) = x + \e^l \Delta_l (x,\tilde{\mu}(\e),\e)$, it follows by differentiation that
			\begin{equation}
				\begin{aligned}
					&\mathcal{A}_\e -I_n = \e^l D\Delta_l (x_H(\e) + \mathcal{O}(\e^l), \mu_H(\e) + \mathcal{O}(\e^l),\e) =  \e^l D \Delta_l (x_H(\e),\mu_H(\e),\e) + \mathcal{O}(\e^{2l}), \\
					&\mathcal{B}_\e = \e^l D^2\Delta_l (x_H(\e) + \mathcal{O}(\e^l), \mu_H(\e) + \mathcal{O}(\e^l),\e) =  \e^l D^2 \Delta_l (x_H(\e),\mu_H(\e),\e) + \mathcal{O}(\e^{2l}), \\
					&\mathcal{C}_\e = \e^l D^3\Delta_l (x_H(\e) + \mathcal{O}(\e^l), \mu_H(\e) + \mathcal{O}(\e^l),\e) =  \e^l D^3 \Delta_l (x_H(\e),\mu_H(\e),\e) + \mathcal{O}(\e^{2l}).
				\end{aligned}
			\end{equation}
			Hence, $\mathcal{A}_\e - I_n = \e^l (A_\e + \mathcal{O}(\e^l))$, $\mathcal{B}_\e = \e^l (B_\e + \mathcal{O}(\e^l))$, and $\mathcal{C}_\e = \e^l (C_\e + \mathcal{O}(\e^l))$. Also, taking \eqref{eq:eta_e^2} into account, we obtain
			\begin{align}
				\eta_\e^2 I_n - \mathcal{A}_\e = \e^l \left(2 i \omega_\e I_n - A_\e  + \mathcal{O}(\e^{l})\right).
			\end{align}

			Considering the definitions of $\mathcal{W}_\e$ and $W_\e$ in combination with the estimates above and the fact that inversion of matrices is a smooth operation, it follows that
			\begin{align} \label{eq:calWepWep}
				\mathcal{W}_\e(u) = \e^{l} \left(W_\e (u) + \mathcal{O}(\e^l)\right).
			\end{align}
			Hence, taking \cref{eq:eta_e,eq:calWepWep} into account, we can rewrite \eqref{eq:formularL1.2} by separating terms of higher order as follows:
			\begin{equation} \label{eq:L_1einter}
				\begin{aligned}
					\mathcal{L}^\e_1 &= \frac{\e^l}{2} \left[\operatorname{Re} \left( (1+ 	\mathcal{O}(\e^l)) \left\langle\bp_{\e,\Pi}, W_\e(\bq_{\e,\Pi})+\mathcal{O}(\e^l) \right\rangle\right) \right] \\
					&= \frac{\e^l}{2} \left[\operatorname{Re}\left\langle\bp_{\e,\Pi}, 	W_\e(\bq_{\e,\Pi}) \right\rangle + \mathcal{O}(\e^l)\right].
				\end{aligned}
			\end{equation}
		
			Finally, since $\eta_\e = 1 + \lambda(\tilde{x}(\e),\tilde{\mu}(\e),\e)$ by \Cref{thmNH->NS}, it follows that $\bq(\tilde{x}(\e),\tilde{\mu}(\e),\e)$ is an eigenvector of $D\Pi_\e^*(\tilde{x}(\e))$ associated to the eigenvalue $\eta_\e$, i.e., we can take $\bq_{\e,\Pi} = \bq(\tilde{x}(\e),\tilde{\mu}(\e),\e)$. Similarly, since $\bq(x_H(\e),\mu_H(\e),\e)$ is an eigenvector of $D\Delta_{l,\e}^*(x_H(\e))$ associated to the eigenvalue $\lambda(x_H(\e),\mu_H(\e),\e)$ by construction, we can take $\bq_\e= \bq(x_H(\e),\mu_H(\e),\e)$. Thus, considering \Cref{thm:mumutilde,thm:xxtilde}, it follows immediately that $\| \bq_{\Pi,\e} - \bq_\e \| = \mathcal{O}(\e^l)$. An analogous argument applied for the transposes of derivatives ensures that $\| \bp_{\Pi,\e} - \bp_\e \| = \mathcal{O}(\e^l)$. Therefore, it follows from \eqref{eq:L_1einter} that
			\begin{align}
				\mathcal{L}_1^\e = \frac{\e^l}{2} \left[\operatorname{Re}\left\langle\bp_{\e,}, W_\e(\bq_{\e}) \right\rangle + \mathcal{O}(\e^l)\right] = \e^l  \left( \omega_\e \, \ell_1^\e + \mathcal{O}(\e^l)\right).
			\end{align}
		\end{proof}
	
		\subsection{The first Lyapunov coefficient of the truncated displacement family}
		
		The main goal of this section is to prove that, if $k$ is the order of truncation, then $\ell_1^\e$ and $\ell_1^{\e,\text{tr:}k}$ are $\mathcal{O}(\e^{k+1})$-close, which is done in \Cref{thm:truncatedellisclose}. First, we need to introduce notation and prove auxiliary results.
		
		An application of the Implicit Function Theorem to $\Delta_{l,\text{tr:}k}$ similar to the one employed in \Cref{sec:ContinuationHopf} yields $\xi_{\text{tr}}(\mu,\e)$ such that $\Delta_{l,\text{tr:}k}(\xi_\text{tr}(\mu,\e),\mu,\e)=0$. By uniqueness, $\xi_\text{tr}(\mu,0) = \xi(\mu,0)$ must hold. Likewise, \Cref{thm:smoothEV} allows us to define $\lambda_\text{tr}(x,\mu,\e) = \alpha_\text{tr}(x,\mu,\e) + i \beta_\text{tr}(x,\mu,\e)$ and $\bq_\text{tr}(x,\mu,\e)$ near $(x_*,\mu_*,0)$ such that $\lambda_\text{tr}(x_*,\mu_*,0) = i\omega_0$, and $\frac{\p \Delta_{l,\text{tr}:k}}{\p x} (x,\mu,\e)$ has $\lambda_\text{tr}(x,\mu,\e)$ as a simple eigenvalue associated to the eigenvector $\bq_\text{tr}(x,\mu,\e)$. We also define $\bp_\text{tr}(x,\mu,\e)$ as the eigenvector of the transpose of $\frac{\p \Delta_{l,\text{tr}:k}}{\p x} (x,\mu,\e)$ associated to $\lambda_{\text{tr}}(x,\mu,\e)$ satisfying the normalization condition $\langle \bp_\text{tr}(x,\mu,\e), \bq_\text{tr}(x,\mu,\e) \rangle = 1$
		
		The same argument used to prove \Cref{thm:deltalhopfpoint} can then be used to establish the following.
		\begin{lemma}\label{thm:deltalhopfpointtruncated}
			If $(x,\mu)\mapsto \Delta_l^{(0)}(x,\mu)$ has a transversal Hopf point at $(x_*,\mu_*)$, there are smooth $x_{\text{tr}}(\e)$, $\mu_{\text{tr}}(\e)$ such that $x_\text{tr}(0)=x_*$, $\mu_\text{tr}(0)=\mu_*$, and $(x,\mu)\mapsto \Delta_l(x,\mu,\e)$ has a locally unique transversal Hopf point at $(x,\mu)=(x_\text{tr}(\e),\mu_\text{tr}(\e))$ for each small $\e$ fixed.	
		\end{lemma}
		Since the $k$-truncated normalized displacement family \eqref{eq:truncateddispfamily} admits a transversal Hopf point $(x_\text{tr}(\e),\mu_\text{tr}(\e))$, we can calculate its first Lyapunov coefficient:
		\begin{align} \label{eq:ell1tredef}
			\ell_1^{\e,\text{tr:}k} = \frac{1}{2\omega_{\e,\text{tr:}k}} \operatorname{Re}  \left\langle\bp_{\e,\text{tr:}k}, W_{\e,\text{tr:}k}(\bq_{\e,\text{tr:}k}) \right\rangle.
		\end{align}
		All terms in the expression are defined exactly as we did when discussing $\ell_1^\e$, except that we are now considering the truncated family in lieu of the full displacement family. For completeness of notation, we define $A_{\e,\text{tr:}k}$, $B_{\e,\text{tr:}k}$, and $C_{\e,\text{tr:}k}$ for the truncated family, so that the quantity $W_{\e,\text{tr:}k}$ can be calculated using \cref{eq:definitionW} by substituting $A_\e$, $B_\e$, $C_\e$, and $\omega_\e$ with their truncated correspondents.
		
		Before continuing, we introduce $\lambda_\text{mat}(M)=\alpha_\text{mat}(M) + i \beta_\text{mat}(M)$, $M \in \R^{n \times n}$ as the smooth continuation provided by \Cref{thm:smoothEV} of the simple eigenvalue $i\omega_0$ of $\frac{\p \Delta_l^{(0)}}{\p x}(x_*,\mu_*)$ as a function of every element of a nearby real matrix $M \in \R^{n \times n}$. In the same fashion, let $\bq_\text{mat}(M)$ and $\bp_\text{mat}(M)$ be smooth eigenvectors, respectively of $M$ and $M^T$, associated to the simple eigenvalue $\lambda_\text{mat}(M)$ such that $\langle \bq_\text{mat}(M), \bp_\text{mat}(M) \rangle = 1$.		
		
		The first auxiliary estimate concerns $\alpha$, $\beta$, and their truncated counterparts. 
		
		\begin{lemma} \label{thm:estimatealphabetatrunc}
			$\alpha(x,\mu,\e) - \alpha_\text{tr}(x,\mu,\e) = \mathcal{O}(\e^{k+1})$ and $\beta(x,\mu,\e) - \beta_\text{tr}(x,\mu,\e) = \mathcal{O}(\e^{k+1})$ in a neighborhood of $(x_*,\mu_*,0)$.
		\end{lemma}
		\begin{proof}
		Uniqueness in \Cref{thm:smoothEV} guarantees that
		\begin{equation}
			\lambda(x,\mu,\e) = \lambda_\text{mat} \left(\frac{\p \Delta_l}{\p x}(x,\mu,\e)\right) \quad \text{and} \quad \lambda_\text{tr}(x,\mu,\e) = \lambda_\text{mat} \left(\frac{\p \Delta_{l,\text{tr:}k}}{\p x}(x,\mu,\e)\right)
		\end{equation}
		in a neighborhood of $(x_*,\mu_*,0)$. In particular, isolating the real and imaginary parts, analogous expressions must hold for $\alpha$ and $\beta$ as well. Moreover, by definition of $\Delta_{l,\text{tr:}k}$ (see \Cref{sec:settingassumptions}), it follows that 
		\begin{equation} \label{eq:thm.xtruncmutrunc-1}
			\frac{\p \Delta_l}{\p x}(x,\mu,\e) - \frac{\p \Delta_{l,\text{tr:}k}}{\p x}(x,\mu,\e)  = \mathcal{O}(\e^{k+1}),
		\end{equation}
		for $(x,\mu,\e)$ close to $(x_*,\mu_*,0)$. Hence, the result follows from smoothness of $\alpha_\text{mat}$ and $\beta_\text{mat}$.
		\end{proof}

		We proceed by comparing $x_H$, $\mu_H$ and $\omega_\e$ with their truncated correspondents.
		\begin{lemma} \label{thm:xtruncmutrunc}
			 The estimates $|x_H(\e)-x_\text{tr}(\e)| = \mathcal{O}(\e^{k+1})$, $|\mu_H(\e)-\mu_\text{tr}(\e)| = \mathcal{O}(\e^{k+1})$, and $|\omega_\e - \omega_{\e,\text{tr:}k}| = \mathcal{O}(\e^{k+1})$ hold in a small neighborhood of $\e=0$.
		\end{lemma}
		\begin{proof}
			On the one hand, $x_H(\e)$ and $\mu_H(\e)$ are uniquely defined by the conditions 
			\begin{align}
				\Delta_l(x_H(\e),\mu_H(\e),\e) = 0 \; \text{and} \; \alpha(x_H(\e),\mu_H(\e),\e)=0
			\end{align}
			near $\e=0$. In particular, the first $k$ derivatives of $x_H(\e)$ and $\mu_H(\e)$ are uniquely defined by
			\begin{align} \label{eq:systemxemue}
				\left\{\begin{array}{l}
					\dfrac{d^{j}}{d \e^j} \; \Delta_{l}(x(\e),\mu(\e),\e) \Big|_{\e=0} =0,\\[6pt]
					\dfrac{d^{j}}{d \e^j}  \;\alpha \left(x(\e),\mu(\e),\e\right) \Big|_{\e=0} =0, \\[6pt]
					j \in \{1,\ldots, k\},
				\end{array} \right.
			\end{align} 
			seen as a system of equations to be solved for $(x'(0),\ldots,x^{(k)}(0))$ and $(\mu'(0),\ldots,\mu^{(k)}(0))$.
			
			On the other hand, $x_\text{tr}(\e)$ and $\mu_\text{tr}(\e)$ are uniquely defined locally by 
			\begin{align}
				\Delta_{l,\text{tr:}k}(x_\text{tr}(\e),\mu_\text{tr}(\e),\e) = 0 \quad \text{and} \quad \alpha_{\text{tr}}(x_\text{tr}(\e),\mu_\text{tr}(\e),\e)=0,
			\end{align}
			so that their derivatives up to $k$-th order are the unique solutions of the similar system
			\begin{align} \label{eq:systemxemuetrunc}
				\left\{\begin{array}{l}
					\dfrac{d^{j}}{d \e^j} \; \Delta_{l,\text{tr:}k}(x(\e),\mu(\e),\e) \Big|_{\e=0} =0,\\[6pt]
					\dfrac{d^{j}}{d \e^j}  \;\alpha_\text{tr} \left(x(\e),\mu(\e),\e\right) \Big|_{\e=0} =0, \\[6pt]
					j \in \{1,\ldots, k\},
				\end{array} \right.
			\end{align} 
			
			Taking into account that $\Delta_l(x,\mu,\e) - \Delta_{l,\text{tr:}k}(x,\mu,\e) = \e^{k+1}R_l(x,\mu,\e)$, it follows that all partial derivatives of $\Delta_l$ and $\Delta_{l,\text{tr}:k}$ up to $k$-th order at $(x,\mu,0)$ must agree. Likewise, \Cref{thm:estimatealphabetatrunc} ensures that all partial derivatives of $\alpha$ and $\alpha_\text{tr}$ up to $k$-th order at $(x,\mu,0)$ are the same. Therefore, \eqref{eq:systemxemue} and \eqref{eq:systemxemuetrunc} define the exact same system. Since its solution must be unique, it follows that the derivatives of $x_H$ and $\mu_H$ up to order $k$ at $\e=0$ agree, respectively, with those of $x_\text{tr}$ and $\mu_\text{tr}$.
		
			For the statement concerning $\omega_\e$, observe that $\omega_\e = \beta(x(\e),\mu(\e),\e)$ by construction. Similarly, $\omega_{\e,\text{tr:}k} = \beta_\text{tr}(x_\text{tr}(\e),\mu_\text{tr}(\e),\e)$. Then, since \begin{equation}
				\begin{aligned}
					\beta(x,\mu,\e) &= \beta_\text{mat} \left(\frac{\p \Delta_l}{\p x}(x,\mu,\e)\right) \\&= \beta_\text{mat}\left(\frac{\p \Delta_{l,\text{tr:}k}}{\p x}(x,\mu,\e)\right) + \mathcal{O}(\e^{k+1}) \\&= \beta_{\text{tr}}(x,\mu,\e) + \mathcal{O}(\e^{k+1}),
				\end{aligned} 
			\end{equation}
			it follows at once that
			\begin{equation}
				\begin{aligned}
					\omega_\e &= \beta(x(\e),\mu(\e),\e) \\&= \beta_{\text{tr}} \Big(x_\text{tr}(\e) + \mathcal{O}(\e^{k+1}),\mu_{\text{tr}}(\e)  + \mathcal{O}(\e^{k+1}),\e\Big)  + \mathcal{O}(\e^{k+1}) \\&= \omega_{\e,\text{tr:}k} + \mathcal{O}(\e^{k+1}).
				\end{aligned}
			\end{equation}
		\end{proof}		
		
		\begin{lemma}\label{thm:AeBeCe}
			There are smooth families $ R^A_{\e,\, \text{tr}:k}$, $R^B_{\e,\, \text{tr}:k}$, and $R^C_{\e,\, \text{tr}:k}$ of, respectively, linear, bilinear and trilinear functions in $\R^n$ such that
			\begin{equation} \label{eq:AeAetrunc}
				\begin{aligned}
					&A_\e = A_{\e,\text{tr:}k} + \e^{k+1} R^A_{\e,\text{tr}:k}, \\
					&B_\e = A_{\e,\text{tr:}k} + \e^{k+1} R^B_{\e,\, \text{tr}:k} ,  \\
					&C_\e = C_{\e,\text{tr:}k} + \e^{k+1} R^C_{\e,\, \text{tr}:k} .
				\end{aligned}
			\end{equation}
		\end{lemma}
		
		\begin{proof}
			For each $N \in \{1,2,3\}$, partial differentiation of \eqref{eq:statementexpansiondeltal} with respect to $x$ up to the $N$-th order at $(x_H(\e),\mu_H(\e))$ yields
			\begin{align}
				D^{(N)} \Delta^*_{l,\e}(x_H(\e)) = \frac{\p ^N\Delta^{(0)}_{l}}{\p x^N} (x_H(\e),\mu_H(\e))  + \cdots + \e^k \frac{\p^N\Delta^{(k)}_{l}}{\p x^N}(x_H(\e),\mu_H(\e)) + \mathcal{O}(\e^{k+1}).
			\end{align}
			Therefore, taking \Cref{thm:xtruncmutrunc} into account, we can replace the argument of each of the functions on the right-hand side with $$\Big(x_{\text{tr}}(\e) + \mathcal{O}(\e^{k+1}),\;\mu_{\text{tr}}(\e) + \mathcal{O}(\e^{k+1})\Big).$$ Thus, expanding near $(x_\text{tr}(\e),\mu_\text{tr}(\e))$ ensures that $A_\e$, $B_\e$ and $C_\e$ can be written as
			\begin{equation}
				\begin{aligned}
					&A_\e = A_\e^{(0)} + \e A_\e^{(1)} + \cdots + \e^k A_\e^{(k)} + \e^{k+1}  R^A_{\e,\text{tr}:k}, \\
					&B_\e = B_\e^{(0)} + \e B_\e^{(1)} + \cdots + \e^k B_\e^{(k)} + \e^{k+1}  R^B_{\e,\text{tr}:k}, \\
					&C_\e = C_\e^{(0)} + \e C_\e^{(1)} + \cdots + \e^k C_\e^{(k)} + \e^{k+1}  R^C_{\e,\text{tr}:k},
				\end{aligned}
			\end{equation}
			where\begin{equation}
				\begin{aligned}
					&A_\e^{(i)} = \frac{\p \Delta^{(i)}_{l}}{\p x} (x_\text{tr}(\e),\mu_\text{tr}(\e)), \\
					&B_\e^{(i)} = \frac{\p^2 \Delta^{(i)}_{l}}{\p x^2} (x_\text{tr}(\e),\mu_\text{tr}(\e)), \\
					&C_\e^{(i)} = \frac{\p^3 \Delta^{(i)}_{l}}{\p x^3} (x_\text{tr}(\e),\mu_\text{tr}(\e)).
				\end{aligned}
			\end{equation}
			The proof is concluded by noticing that $S_{\e,\text{tr:}k} = S_\e^{(0)} + \e S_\e^{(1)} + \cdots + \e^k S_\e^{(k)}$, where $S$ represents any of the symbols $A$, $B$, or $C$.
		\end{proof}
		
		Finally, we prove the main estimate of this section.		
		\begin{lemma} \label{thm:truncatedellisclose}
			The first Lyapunov coefficients $\ell_1^\e$ and $\ell_1^{\e,\text{tr:}k}$ are $\mathcal{O}(\e^{k+1})$-close.
		\end{lemma}
		\begin{proof}			
			The uniqueness property in \Cref{thm:smoothEV} ensures that
			\begin{equation} \label{eq:qmatqeps}
				\bq_\e = \bq_\text{mat} \left(\frac{\p \Delta_l}{\p x}(x(\e),\mu(\e),\e)\right) \quad \text{and} \quad \bq_{\e,\text{tr:}k} = \bq_\text{mat} \left(\frac{\p \Delta_{l,\text{tr:}k}}{\p x}(x_\text{tr}(\e),\mu_{\text{tr}}(\e),\e)\right).
			\end{equation}
			Taking \Cref{thm:xtruncmutrunc} into account, as well as the definition of $\Delta_{l,\text{tr:}k}$, one can easily verify that
			$$\frac{\p \Delta_l}{\p x}(x(\e),\mu(\e),\e)=\frac{\p \Delta_{l,\text{tr:}k}}{\p x}(x_\text{tr}(\e) ,\mu_{\text{tr}}(\e) ,\e) + \mathcal{O}(\e^{k+1}).$$
			Hence, since $\bq_\text{mat}$ is smooth, it follows from \eqref{eq:qmatqeps} that
			\begin{equation} \label{eq:bqebqetrun}
				\bq_\e = \bq_{\e,\text{tr:}k} + \mathcal{O}(\e^{k+1}).
			\end{equation}
			A similar argument applied to $\bp_{\e}$ and $\bp_{\e,\text{tr:}k}$ yields
			\begin{equation}\label{eq:bpebpetrun}
				\bp_\e = \bp_{\e,\text{tr:}k} + \mathcal{O}(\e^{k+1}).
			\end{equation}

			From \Cref{thm:xtruncmutrunc}, it follows that $\omega_\e =\omega_{\e,\text{tr:}k} +\mathcal{O}(\e^{k+1})$. Additionally, \Cref{thm:AeBeCe} and the definitions of $W_\e$ and $W_{\e,\text{tr:}k}$ ensure that
			\begin{align}
				W_\e(u) = W_{\e,\text{tr:}k}(u) + \mathcal{O}(\e^{k+1}).
			\end{align}
			Therefore, considering the definitions \eqref{eq:ell1edef} and \eqref{eq:ell1tredef} of $\ell_1^\e$ and $\ell_1^{\e,\text{tr:}k}$, we finally obtain
				\begin{equation}
					\ell_1^\e = \ell_1^{\e,\text{tr:}k} + \mathcal{O}(\e^{k+1}).
				\end{equation}
			\end{proof}
			
			\subsection{Final argument}
			We have assumed that $\dot x = \Delta^{(0)}_l(x,\mu)$ has a transversal Hopf point $(x_*,\mu_*)$. An application of \Cref{thmNH->NS} ensures that, for each small $\e\neq0$, the family $(x,\mu) \mapsto \Pi(x,\mu,\e)$ has a transversal Neimark-Sacker point without strong resonances at a point $(\tilde{x}(\e),\tilde{\mu}(\e))$. Moreover, applying \Cref{thm:L1ell1,thm:truncatedellisclose}, it follows that, for sufficiently small $\e \neq0$, the first Lyapunov coefficient $\mathcal{L}_1^\e$ associated to this Neimark-Sacker satisfies
			\begin{align}
				\mathcal{L}_1^\e =  \e^l  \left( \omega_{\e} \, \ell_1^{\e,\text{tr:}k} + \mathcal{O}(\e^m)\right) = \e^l \left(\omega_\e \sum_{j=0}^{m-1} \e^j \ell^{\text{tr:}k}_{1,j} + \mathcal{O}(\e^m) \right),
			\end{align}
			where $m := \min \{l,k+1\}$.
			
			Since $\omega_\e$ is close to $\omega_0>0$, and since there is $j \in \{1,\ldots,m-1\}$ such that $\ell^{\text{tr:}k}_{1,j}\neq0$ by hypothesis, we conclude that $\mathcal{L}_1^\e \neq 0$ for sufficiently small $\e \neq0$. Hence, the family $(x,\mu) \mapsto \Pi(x,\mu,\e)$ is a generic Neimark-Sacker family at $(\tilde{x}(\e),\tilde{\mu}(\e))$ and must undergo a Neimark-Sacker bifurcation at $(\tilde{x}(\e),\tilde{\mu}(\e))$ by \Cref{thm:NS}, concluding the proof.

\appendix

\section{Auxiliary results concerning eigenpairs}
\subsection{Smoothness of simple eigenpairs}
We begin by proving a result concerning smoothness of simple eigenpairs of parameterized families of matrices.
\begin{proposition}\label{thm:smoothEV}
		Let $A(q) \in \R^{n \times n}$ and $\zeta(q) = X(q)+iY(q)  \in \mathbb{C}^n$, , $n \in \mathbb{N^*}$ be, respectively, a smooth parameterized family of matrices and of vectors, with $q \in \R^k$, $k \in \mathbb{N^*}$. Suppose that $\lambda_0 = a_0+ib_0 \in \mathbb{C}$ is a simple eigenvalue of $A(0)$ associated to the eigenvector $w_0 = u_0 +i v_0\in \mathbb{C}^n$, and assume that $\langle w_0, \zeta(0) \rangle_{\mathbb{C}} \neq0$. Then, there is $r>0$ and a smooth pair $(\lambda(q),w(q))$ defined for $\|q\| <r$ such that $\lambda(q) = a(q) + i b(q)$ is a simple eigenvalue of $A(q)$ associated to the eigenvector $w(q) = u(q) + i v(q)$ satisfying $\langle w(q),\zeta(q)\rangle_\mathbb{C} = \langle w_0, \zeta(0)\rangle_\mathbb{C}$. Moreover, $(\lambda(q),w(q))$ is unique in the following sense: there is a neighborhood of $(\lambda_0,w_0)$ such that, for each $q$ with $\|q\| <r$, no other pair $(\lambda,w)$ in this neighborhood satisfies $A(q)w = \lambda w$ and $\langle w, \zeta(q) \rangle_{\mathbb{C}} = $ $\langle w_0, \zeta(0) \rangle_{\mathbb{C}} $ simultaneously.
\end{proposition}
\begin{proof}
	Observe that 
	\begin{align}
		\big(A(q) - (a+ib) I_n\big) (u+iv) = \big(A(q) u -a u + bv\big)  + i \big(A(q) v-av-bu\big),
	\end{align}
	and 
	\begin{align}
		\langle u+ iv, X(q)+iY(q)\rangle_\mathbb{C} = \left(\langle u,X(q)\rangle_\R + \langle v,Y(q)\rangle_\R\right) + i\left(\langle v,X(q)\rangle_\R - \langle u,Y(q)\rangle_\R\right)  
	\end{align}
	Thus, define \begin{equation}
		\begin{aligned}
			&F_1(a,b,u,v,q)=A(q) u -a u + bv,\\
			&F_2(a,b,u,v,q) = A(q) v-av-bu, \\
			&F_3(a,b,u,v,q) = \langle u,X(q) \rangle_\R + \langle v,Y(q)\rangle_\R,\\
			&F_4(a,b,u,v,q) = \langle v,X(q)\rangle_\R - \langle u,Y(q)\rangle_\R,
		\end{aligned}
	\end{equation}
	and $F=(F_1,F_2,F_3,F_4) \in \R^n \times \R^n \times \R \times \R$,
	which satisfies $$F(a_0,b_0,u_0,v_0,0)=\big(0,0,\operatorname{Re}\langle w_0, \zeta(0)\rangle_\mathbb{C}, \operatorname{Im}\langle w_0, \zeta(0)\rangle_\mathbb{C}\big).$$
	
	Now, taking the derivative of $F$ with respect to $(a,b,u,v)$ at $(a_0,b_0,u_0,v_0,0)$, we obtain the matrix
	\begin{align}
		DF(a_0,b_0,u_0,v_0,0) = 
		\left[\begin{array}{c|c|c|c}
			- u_0 & v_0 & A(0) - a_0 I_n & b_0 I_n \\ \hline
			-v_0 & - u_0 & -b_0I_n & A(0) - a_0 I_n \\ \hline 
			0 & 0 & X(0)^T & Y(0)^T \\ \hline
			0 & 0 &  -Y(0)^T & X(0)^T 
		\end{array}\right].
	\end{align}
	To prove that this is invertible, let $(r,s,\nu,\omega) \in \R \times \R  \times \R^n \times \R^n$ be in its kernel. Thus, it follows that
	\begin{align} \label{eq:thmsmoothEV-system}
		\left\{\begin{array}{l}
			A(0) \nu -a_0\nu + b_0 \omega = ru_0 -sv_0, \\
			A(0) \omega - b_0 \nu -a_0 \omega = rv_0 + su_0, \\
			X(0)^T \cdot \nu + Y(0)^T \cdot \omega = 0, \\
			X(0)^T \cdot \omega - Y(0)^T \cdot \nu = 0.
		\end{array} \right.
	\end{align}
	
	The first two equations can be written more compactly as
	\begin{equation}
		\Big(A(0) - (a_0 + i b_0) I_n \Big) (\nu + i \omega) = (r+is) (u_0+iv_0).
	\end{equation}
	Thus, since the eigenvalue $\lambda_0 = a_0+ib_0$ of $A(0)$, associated to the eigenvector $u_0+iv_0$, is simple, it follows that $r+is =0$. Hence, $\nu + i \omega$ is also an eigenvector associated to $\lambda_0$, meaning that it is of the form $z \, (u_0+iv_0)$, with $z \in \mathbb{C}$.
	
	On the other hand, the last two equations of \cref{eq:thmsmoothEV-system} are equivalent to
	\begin{equation}
		\langle u_0+i v_0 , \nu + i \omega \rangle_\mathbb{C} =0.
	\end{equation}
	Therefore, considering that $\nu+i \omega = z \, (u_0+iv_0)$, it follows that
	\begin{align}
		z \, \langle w_0, \zeta(0)\rangle_\mathbb{C}= 0,
	\end{align}
	so that, since $\langle w_0, \zeta(0)\rangle_\mathbb{C}\neq0$, it can only be that $z=0$, i.e., $\nu=\omega=0$. 
	
	We have thus concluded that the kernel of $DF(a_0,b_0,u_0,v_0,0)$ is equal to $\{0\}$, so that it must be invertible. Thus, we apply the Implicit Function Theorem to obtain $\lambda(q) = a(q)+ib(q)$ and $w(q) = u(q) +i v(q)$ as wished.
\end{proof}

\subsection{Path-continuity of eigenvalues of matrix depending on a real parameter}
At a point for which a matrix family $A(q) \in \R^{n \times n}$ has repeated eigenvalues, the question of smoothness (and indeed continuity) becomes more complicated. For our purposes, we present a result due to Kato \cite[Chapter 2, Section 5]{Kato1995}, concerning continuity of eigenvalues of a matrix depending on a real parameter. It can be stated as follows.

\begin{proposition} \label{thm:lemmaKato}
	Let $A(t) \in \R^{n \times n}$, $n \in \mathbb{N^*}$ be a smooth parameterized family of matrices with $t$ in an open interval $I \subset \R$. Then, there exist $n$ continuous functions $\eta_i(t)$, $i \in \{1,\ldots,n\}$ such that $(\eta_1(t),\ldots,\eta_n(t))$ is the $n$-tuple of eigenvalues (counting algebraic multiplicity) of $A(t)$.
\end{proposition}

\section*{Acknowledgements}
The author of this paper is supported by the S\~{a}o Paulo Research Foundation (FAPESP), Brazil, grant \# 2026/04931-9.

\bibliographystyle{abbrv}
\bibliography{references}

\end{document}